\documentclass[11pt]{article}

\usepackage[margin=1in]{geometry}
\usepackage{amsmath,amssymb,amsthm,mathtools,enumitem}
\usepackage[T1]{fontenc}
\usepackage[hidelinks]{hyperref}
\usepackage{algorithm}
\usepackage{float}
\usepackage{xcolor}
\usepackage{graphicx}
\usepackage{booktabs}

\newtheorem{theorem}{Theorem}[section]
\newtheorem{proposition}[theorem]{Proposition}
\newtheorem{lemma}[theorem]{Lemma}

\theoremstyle{definition}
\newtheorem{definition}[theorem]{Definition}
\newtheorem{example}[theorem]{Example}
\newtheorem{remark}[theorem]{Remark}

\DeclareMathOperator{\grad}{grad}

\newcommand{\R}{\mathbb{R}}
\newcommand{\Rp}{\mathbb{R}_{+}}
\newcommand{\Rpp}{\mathbb{R}_{++}}
\newcommand{\bbL}{\mathbb{L}}
\newcommand{\calA}{\mathcal{A}}

\newcommand{\N}{\mathbb{N}}

\newcommand{\abs}[1]{\left|#1\right|}

\title{Intrinsic sharp and smooth augmented Lagrangian methods for constrained optimization on Riemannian manifolds\thanks{This work has been supported by FAPESP (grants 2022/05803-3 and 2023/08706-1) and CNPq (grants 302073/2022-1 and 304666/2021-1).}}

\author{
  E. G. Birgin\thanks{Department of Computer Science, Institute of Mathematics and Statistics, University of S\~ao Paulo, Rua do Mat\~ao, 1010, Cidade Universit\'aria, 05508-090, S\~ao Paulo, SP, Brazil. E-mail: egbirgin@ime.usp.br}
\and
  O. P. Ferreira\thanks{Instituto de Matem\'atica e Estat\'istica, Universidade Federal de Goi\'as, 74001-970, Goi\^ania, Brazil. E-mails: \{orizon,lfprudente,jgmelo\}@ufg.br.}
\and
  G. Haeser\thanks{\raggedright Department of Applied Mathematics, University of S\~ao Paulo, S\~ao Paulo, SP, Brazil. E-mail: ghaeser@ime.usp.br.}
  \and
  J. G. Melo\footnotemark[2]
\and
  L. F. Prudente\footnotemark[2]
}

\begin{document}
\maketitle

\begin{abstract}
We study equality  and inequality constrained optimization on smooth complete Riemannian manifolds, treating the manifold as the intrinsic search space and the additional constraints through augmented Lagrangian models. Starting from a sharp  \(\ell_1\)-Lagrangian, we show that its support-function structure generates effective multipliers satisfying the KKT sign convention. This mechanism motivates two differentiable intrinsic models based on admissible smooth \(\ell_1\)-approximations, shifted and multiplicative \(\ell_1\)-type augmented Lagrangians. For both models, the Riemannian gradient of the augmented Lagrangian coincides with the gradient of the classical Riemannian Lagrangian evaluated at the corresponding effective multipliers, allowing the convergence analysis to be carried out in Lagrangian form. Under a  Riemannian generalized Mangasarian--Fromovitz constraint qualification, we establish boundedness of the associated effective-multiplier subsequence, and show that the corresponding accumulation point satisfies  the KKT conditions. The resulting framework connects sharp exact \(\ell_1\)-penalization, smooth augmented Lagrangian models, and intrinsic first-order optimality on Riemannian manifolds. Applications on the sphere and the positive definite manifold illustrate the scope of the proposed framework.
\end{abstract}

\begingroup\emergencystretch=3em
\noindent\textbf{Keywords:} Augmented Lagrangian methods; constrained optimization on manifolds; exact penalty; smoothing;  sharp Lagrangian; effective multipliers.\par
\endgroup

\section{Introduction}

Let \({\mathbb M}\) be an \(n\)-dimensional smooth complete Riemannian manifold.
We consider the constrained Riemannian optimization problem
\begin{equation}\label{eq:PNL}
{\rm Minimize}_{p\in\operatorname{\mathbb M}} f(p) \quad\text{subject to}\quad h(p)=0, \qquad g(p)\le 0,
\end{equation}
where \(f:{\mathbb M}\to\R\), \(h=(h_1,\ldots,h_s):{\mathbb M}\to\R^s\), and \(g=(g_1,\ldots,g_m):{\mathbb M}\to\R^m\) are continuously differentiable.
Throughout the paper, equality-related quantities are omitted when \(s=0\), inequality-related quantities are omitted when \(m=0\), and sums over empty index sets are understood as zero.

Unconstrained optimization on Riemannian manifolds is now a well-established topic and should not be viewed only as an abstract generalization of Euclidean optimization.
Its relevance comes from two complementary perspectives.
First, it extends the Euclidean theory, since \(\mathbb R^n\) is itself a Riemannian manifold.
Second, and more importantly for applications, it provides an intrinsic way to handle structured constrained Euclidean optimization problems whose feasible sets are smooth manifolds.
In this viewpoint, the geometric relations defining the manifold are incorporated into the search space itself, rather than treated as external constraints through projections, penalty terms or Lagrange multipliers.
For instance, this is the case in optimization on spheres, orthogonality-type models, clustering formulations and Wasserstein-related applications; see, e.g., \cite{Carson2017,FerreiraIusem2014,Jiang2023,Jiang2024}.
This intrinsic viewpoint has led to several algorithmic developments for unconstrained Riemannian optimization, including trust-region, quasi-Newton, proximal-gradient and proximal-Newton methods.
These methods are formulated directly on the manifold and therefore exploit its geometric structure rather than treating it as a set of external constraints; see, for example, \cite{Absil2007,Boumal2022Book,Ferreira2019,HuangAbsil2015,Huang2015,Huang2022,Wutao2024}.

The problem considered in this paper starts where the preceding viewpoint no longer suffices.
The manifold still represents an intrinsic geometric structure, but the feasible set is now further restricted by explicit equality and inequality constraints.
Thus, Problem~\eqref{eq:PNL} combines two levels of structure, namely,  the Riemannian geometry of the underlying space and the classical constraint structure of nonlinear programming.
In this intrinsically constrained setting, penalty terms, augmented Lagrangians and Lagrange multipliers  can be used, not to describe the manifold itself, but to handle the additional constraints imposed on it; see, for instance, \cite{andreani2024,AndreaniCoutoFerreiraHaeserPrudente2026, Bertsekas1982,BirginMatinez2014,Deng2023,Obara2022,Liu_Boumal2020}.
Many relevant problems are naturally formulated in this form, including orthogonality-constrained models, projection-type problems, Wasserstein-related formulations and other constrained problems on matrix manifolds; see, e.g., \cite{Jiang2024,Jiang2023,Lai2024,Liu_Boumal2020,Obara2022}.
At the same time, one should not ignore the Riemannian machinery by treating the manifold merely as an ambient constraint set.
Formulating optimality conditions and algorithms intrinsically allows one to exploit tangent spaces, Riemannian gradients, retractions and geodesic structure, leading both to a cleaner theory and to practical advantages that have been demonstrated in several recent works; see \cite{andreani2024,AndreaniCoutoFerreiraHaeserPrudente2026, BergmannHerzog2019,Deng2023,Boumal2024,Lai2024,Yamakawa2022}.

A classical way to handle explicit constraints is to replace the constrained problem by a sequence of unconstrained subproblems generated by penalty or augmented Lagrangian models.
In the Euclidean setting, exact penalties and augmented Lagrangians are standard tools in constrained optimization and variational analysis; see, for example, \cite{Bertsekas1982,BirginMatinez2014,DiPilloGrippo1989,rockafellar1998variational,zangwill1967}.
Within this framework, the sharp Lagrangian plays a distinguished role.
It combines an exact \(\ell_1\)-type penalty with a Lagrange multiplier term and can be viewed as a particular augmented Lagrangian in the sense of Rockafellar and Wets; see \cite[Example~11.58]{rockafellar1998variational}.
This construction has been used to study duality, exact penalization and primal-dual schemes for nonconvex and nonsmooth problems, including sharp augmented Lagrangian duality and modified subgradient methods; see \cite{BurachikGasimovIsmayilovaKaya2006,BurachikIusemMelo2010, HuangYang2003}.
It is also closely related to the existence of augmented Lagrange multipliers, since for the sharp Lagrangian this existence can be reduced to the exactness of the associated \(\ell_1\)-penalty function; see \cite{Dolgopolik2017}.

The present paper takes the sharp  construction as its point of departure and develops it intrinsically on a Riemannian manifold.
We regard the sharp Lagrangian as a nonsmooth variational prototype whose support-function structure explains how exact \(\ell_1\)-type terms generate effective multipliers through subdifferential calculus; see \cite[Example~11.58]{rockafellar1998variational} and \cite{BurachikGasimovIsmayilovaKaya2006,BurachikIusemMelo2010,Dolgopolik2017,HuangYang2003}.
Equality and inequality constraints are represented by support functions of constraintwise multiplier intervals,  shifted symmetric intervals for equality constraints and one-sided intervals contained in \(\R_+\) for inequality constraints.
Consequently, the KKT sign structure is encoded directly in the sharp model, and approximate subdifferential stationarity can be written in classical Riemannian Lagrangian form.
We then replace the nonsmooth scalar blocks with admissible smooth \(\ell_1\)-approximations while preserving this multiplier interpretation.
The resulting smooth models $\mathbb L(\cdot,\bar\lambda,\bar\mu,\rho,\sigma)$ depend on previous Lagrange multipliers approximations $(\bar\lambda, \bar\mu)$ and  positive penalty parameters $\rho$ and $\sigma$, where an identity of the following form is paramount:
\begin{equation}\label{eq:grad-id}
\grad\mathbb L(p,\bar\lambda,\bar\mu,\rho,\sigma) = \grad L(p,\lambda^+,\mu^+).
\end{equation}
Here \(L\) is the classical Riemannian Lagrangian of Problem~\eqref{eq:PNL} and \((\lambda^+,\mu^+)\) are the effective multipliers generated by the smooth model.
Thus, smoothing is used not merely to approximate an exact penalty function, but to obtain a differentiable realization of the sharp multiplier-generating mechanism.
This viewpoint keeps the variational root of exact penalization, but places it in a form suitable for smooth Riemannian algorithms, where the geometry of the manifold is exploited rather than treated as an external constraint.

Sharp augmented Lagrangian methods have traditionally been studied from a duality perspective, with emphasis on exact penalization, augmented dual problems, and modified subgradient schemes for nonconvex optimization; see \cite{BurachikGasimovIsmayilovaKaya2006,BurachikIusemMelo2010,HuangYang2003,Dolgopolik2017}.
More recently,  a smoothing approach for Euclidean nonlinear programs with equality constraints appeared in \cite{RomeroFernandezTorres2024}.
Their approach is based on an auxiliary scalar variable that relates the sharp and Powell--Hestenes--Rockafellar augmented Lagrangians, leading to exact dual and inexact primal algorithms.
The present work is related to this line of research but follows a different construction.
We formulate the problem intrinsically on a Riemannian manifold and represent equality and inequality constraints through constraintwise multiplier intervals whose support functions generate effective multipliers with the KKT sign structure.
We then smooth the corresponding scalar constraint blocks directly through a broad class of admissible \(\ell_1\)-smoothing functions, which includes standard hyperbolic, density-based, and log-cosh approximations; see \cite{Bagul2021,charbonnier1997deterministic,chen1996class}.
This construction yields the shifted and multiplicative smooth models, both satisfying the effective-multiplier gradient identity \eqref{eq:grad-id}.
Parameters  \(\delta,\kappa\in\{0,1\}\) provide a unified description of the two smooth models and of the classical and safeguarded reference-multiplier updates, respectively.
For the hyperbolic smoothing, the multiplicative construction is closely related, up to an additive constant and a reparameterization, to the Euclidean hyperbolic augmented Lagrangian of \cite{birgin2025global}.
The framework extends the smoothing mechanisms used in the intrinsic \(\ell_1\)-exact penalty method of \cite{birgin2025smoothing}.
Accordingly, our contribution is not the general idea of smoothing a sharp augmented Lagrangian, but an intrinsic effective-multiplier framework that connects a sharp support-function model with two smooth realizations and establishes feasibility and KKT convergence under the Riemannian GMFCQ.
To the best of our knowledge, this specific intrinsic combination of ingredients has not been analyzed previously.

The convergence analysis follows the same effective-multiplier principle for the three models considered in the paper.
For the sharp scheme, approximate subdifferential stationarity yields approximate Riemannian Lagrangian stationarity, while the residual-based penalty updates exclude persistent constraint violation.
For the two smooth schemes, the gradient identity \eqref{eq:grad-id}, the residual-based parameter updates, and the adaptive smoothing rules provide the corresponding mechanism without auxiliary vanishing control sequences.
At every primal accumulation point satisfying the Riemannian GMFCQ, we prove boundedness of the effective multipliers, feasibility, and the KKT conditions for Problem~\eqref{eq:PNL}.

The paper is organized as follows.
Section~\ref{sec:aux} introduces the Riemannian notation, the KKT conditions, the Riemannian GMFCQ, and an abstract multiplier-boundedness result.
Section~\ref{sec:sharp-motivation} develops the sharp Rockafellar--Wets-type \(\ell_1\)-model, its effective multipliers, and its convergence analysis.
Section~\ref{subsec:smoothingfunctions} introduces admissible \(\ell_1\)-smoothing functions and representative examples.
Section~\ref{sec:smooth-l1} presents the shifted and multiplicative smooth augmented Lagrangians, the unified algorithm, and its convergence analysis.
Section~\ref{sec:numerical-experiments} discusses representative constrained optimization models on the sphere and the positive definite manifold.
Final remarks are given in Section~\ref{sec:conclusion}.

\section{Preliminaries on Riemannian manifolds and notation} \label{sec:aux}

In this section, we fix the Riemannian notation used throughout the paper.
Basic facts on Riemannian manifolds can be found, for example, in \cite{Boumal2022Book,Lang1995,Sakai1996,Loring2011}.

Let \({\mathbb M}\) be an \(n\)-dimensional smooth Riemannian manifold endowed with a Riemannian metric \(\langle\cdot,\cdot\rangle\), and denote by
\(\|\cdot\|\) the corresponding norm.
The tangent space at \(p\in{\mathbb M}\) is denoted by \(T_p{\mathbb M}\).
If \(U\subset{\mathbb M}\) is open and \(\varphi:U\to\mathbb R\) is differentiable, its Riemannian gradient is the vector field \(\grad \varphi\) defined by \( \langle \grad \varphi(p),v\rangle= d\varphi(p)[v],\) for all  \(v\in T_p{\mathbb M},\ p\in U.\)\ The Riemannian distance between \(p,q\in{\mathbb M}\) is denoted by \(d(p,q)\).
Throughout the paper, \({\mathbb M}\) is assumed to be complete.
Let \(\bar p\in{\mathbb M}\).
There exists a geodesically convex neighborhood \(U\) of \(\bar p\), that is, any two points of \(U\) are joined by a unique geodesic segment contained in \(U\).
Hence, if \( \lim_{k\to+\infty}p_k=\bar p\), then for all sufficiently large \(k\) the parallel transport from \(p_k\) to \(\bar p\) along this geodesic is well defined.
We denote it by \({\rm P}_{p_k\bar p}:T_{p_k}{\mathbb M}\to T_{\bar p}{\mathbb M}.\)
Accordingly, for \(v_k\in T_{p_k}{\mathbb M}\) and \(\bar v\in T_{\bar p}{\mathbb M}\), we write \(\lim_{k\to+\infty} v_k=\bar v\), whenever \(\lim_{k\to+\infty} \big\|{\rm P}_{p_k\bar p}v_k-\bar v\big\|=0.\)
Since parallel transport is an isometry, the relation \(\lim_{k\to+\infty} v_k=0\) is equivalent to \(\lim_{k\to+\infty}\|v_k\|=0\).
This convention will be used whenever stationarity residuals and gradient combinations are passed to the limit along sequences of points on the manifold.

In the following, we introduce the positive-linear dependence condition,  an important concept  in understanding constraint qualifications.  
 \begin{definition}\label{d:positive-linearly-dependent}
 Let $U= \{u_1, \dots , u_s\}$  and  $V = \{v_1, \dots , v_m\}$  be finite multisets in  $T_{p}{\mathbb M}$, that is, repetition of the same element is allowed.
Then $U\cup V$ is said to be positive-linearly dependent if there exist $a=(a_1, \ldots,  a_s) \in \R^{s}$ and $b=(b_1, \ldots, b_m) \in \R^{m}_+$ such that $(a,b)\neq 0$ and
$
\sum_{i=1}^s a_iu_i+ \sum_{j=1}^mb_jv_j=0.
$
Otherwise, $U\cup V$ is said to be positive-linearly independent.
\end{definition}

Throughout the paper, we set \(\mathbb N:=\{1,2,\ldots\},\) and \(\mathbb N_0:=\{0\}\cup\mathbb N \).
The index \(0\) is reserved for initial points, while the generated sequences are indexed by \(k\in\mathbb N\).
For \(t\in\R\), set \(t_+:=\max\{t,0\}\) and \(t_-:=\min\{t,0\}\).
Thus \(t_+=(t+\abs{t})/2\) and \(t_-=(t-\abs{t})/2\).
We also use the multivalued sign convention \(\operatorname{sign}(t)=\{1\}\) if \(t>0\), \(\operatorname{sign}(0)=[-1,1]\), and \(\operatorname{sign}(t)=\{-1\}\) if \(t<0\).
In the following, we introduce some basic  terminology related to Problem~\eqref{eq:PNL} that will be used throughout the paper.
The feasible set associated with Problem~\eqref{eq:PNL} is defined by
\begin{equation}\label{eq:feasible-set}
\Omega:= \left\{ p\in{\mathbb M}: h(p)=0,\quad g(p)\leq 0 \right\}.
\end{equation}
For  given $\lambda\in\R^s$ and $\mu\in\R_+^m$, the Lagrangian function $L(\cdot,\lambda,\mu):{\mathbb M}\to\R$ associated with Problem~\eqref{eq:PNL} is defined by
\begin{equation}\label{eq:lagrangian}
L(p,\lambda,\mu):=f(p)+\sum_{i=1}^s \lambda_i h_i(p)+\sum_{j=1}^m \mu_j g_j(p).
\end{equation}
Since $f$, $h$, and $g$ are continuously differentiable, the gradient of $L(\cdot,\lambda,\mu)$ with respect to the primal variable is given by
\begin{equation}\label{eq:grad-lagrangian}
\grad L(p,\lambda,\mu) = \grad f(p) +\sum_{i=1}^s \lambda_i \grad h_i(p) +\sum_{j=1}^m \mu_j \grad g_j(p).
\end{equation}
For a feasible point $\bar p\in\Omega$, we denote by
\begin{equation}\label{eq:active-set}
\calA(\bar p):=\{j\in\{1,\ldots,m\}: g_j(\bar p)=0\}
\end{equation}
the set of active inequality constraints at $\bar p$.
We say that the Karush--Kuhn--Tucker conditions are satisfied at $\bar p\in{\mathbb M}$ when there exist multipliers $\bar\lambda\in\R^s$ and $\bar\mu\in \R_+^m$ such that the following conditions hold:
\begin{enumerate}[label={\rm(\roman*)}]
\item $\bar p\in\Omega$;
\item $\grad L(\bar p,\bar\lambda,\bar\mu)=0$;
\item $\bar\mu_j=0$ for all $j\notin\calA(\bar p)$, equivalently, $\bar\mu_j g_j(\bar p)=0$ for all $j\in\{1,\ldots,m\}$.
\end{enumerate}

\begin{definition}\label{def:kkt}
A point $\bar p\in{\mathbb M}$ is called a \emph{Karush--Kuhn--Tucker point}, or simply a \emph{KKT point}, of Problem~\eqref{eq:PNL} if there exist $\bar\lambda\in\R^s$ and $\bar\mu\in\R_+^m$ such that $\bar p$, $\bar\lambda$, and $\bar\mu$ satisfy the three conditions above.
\end{definition}

A constraint qualification (CQ) is a structural condition that ensures the validity of suitable multiplier-based optimality conditions at local solutions.
In the convergence analysis below, generalized Mangasarian--Fromovitz constraint qualification  will be used at possibly infeasible accumulation points to prove boundedness of the effective multipliers.
For further details on constraint qualifications and sequential optimality conditions in the Riemannian setting, see \cite{andreani2024,BergmannHerzog2019,Yamakawa2022}.
We next recall the constraint qualification used in the analysis of Problem~\eqref{eq:PNL}.
To simplify the notation, we first present the following definitions: For  a given ${\bar p}\in {\mathbb M}$ define
\begin{equation}
\label{eq:ap} {\cal A}_{+}({\bar p}):=\left\{j\in \{1, \ldots, m\}:~g_j({\bar p})\geq 0\right\},
\end{equation} 
and,   for each $q\in {\mathbb M}$,  ${\cal I}\subseteq \{1, \ldots, s\}$ and   ${\cal J}\subseteq \{1, \ldots, m\}$, define the  indexed family $  {\cal D}({q}, {\cal I}, {\cal J})\subset T_{q}{\mathbb M}$ as
\begin{equation}
\label{eq:apb} {\cal D}({q}, {\cal I}, {\cal J}):=\{\grad h_i(q) :~i\in{\cal I} \}\cup\{\grad g_j(q):~j \in {\cal J}\}.
\end{equation} 

Next we  introduce the concept of Riemannian generalized MFCQ.
\begin{definition}\label{def:generalized-MFCQ}
We say that \(\bar p\in{\mathbb M}\), not necessarily feasible, satisfies the
\emph{Riemannian generalized Mangasarian--Fromovitz constraint qualification} (GMFCQ)
for Problem~\eqref{eq:PNL} if there are no multipliers
\(\lambda\in\R^s\) and \(\mu\in\Rp^m\), with \((\lambda,\mu)\neq 0\) and
\(\mu_j=0\) for all \(j\notin{\cal A}_{+}(\bar p)\), such that
\(
        \sum_{i=1}^s \lambda_i\grad h_i(\bar p)
        +
        \sum_{j\in{\cal A}_{+}(\bar p)} \mu_j\grad g_j(\bar p)
        =
        0.
\)
Equivalently, the family \({\cal D}\bigl(\bar p,\{1,\ldots,s\},{\cal A}_{+}(\bar p)\bigr)\) is positive-linearly independent in \(T_{\bar p}{\mathbb M}\).

\end{definition}

\begin{remark}\label{rem:generalized-MFCQ}
If \(\bar p\in\Omega\), then \({\cal A}_{+}(\bar p)={\cal A}(\bar p)\), and Definition~\ref{def:generalized-MFCQ} reduces to the usual Riemannian MFCQ written in abnormal-multiplier form.
If \(\bar p\) is not feasible, the set \({\cal A}_{+}(\bar p)\) contains the violated inequality constraints and the active inequality constraints.
Thus the condition rules out nonzero abnormal multiplier combinations involving the equality gradients and the gradients of all nonnegative inequality constraints at \(\bar p\).
Moreover, under some mild conditions, one can show that  the Riemannian generalized MFCQ ensures boundedness of  multipliers approximation sequences generated by augmented Lagrangian schemes, as shown in the following.
This property will be essential to show that the augmented Lagrangian schemes proposed here generate KKT points with associated Lagrange multipliers.
\end{remark}

\begin{lemma}\label{lem:basic-abstract}
Consider a sequence \((p^k,\lambda^k,\mu^k)_{k\in\N}\subset {\mathbb M} \times\R^s\times\Rp^m\), and assume that \(\lim_{k\in\N}p^k=\bar p\).
Assume also the following:
\begin{enumerate}[label={\rm(\roman*)}]
\item the sequence \((\|\grad L(p^k,\lambda^k,\mu^k)\|)_{k\in\N}\) is bounded;
\item \(\lim_{k\in\N}\mu_j^k=0\) for every \(j\notin\calA_+(\bar p)\);
\item the point \(\bar p\) satisfies the Riemannian GMFCQ.
\end{enumerate}
Then  the sequence \((\lambda^k,\mu^k)_{k\in\N}\) is bounded.
\end{lemma}
\begin{proof}
Suppose, by contradiction, that \((\lambda^k,\mu^k)_{k\in\N}\) is unbounded.
Passing to an infinite subset \(K\subset\N\), if necessary, we may assume that \((\|(\lambda^k,\mu^k)\|)_{k\in K}\) tends to \(+\infty\) and
\begin{equation}\label{eq:aux-multiplierssharphat}
\lim_{k\in K}\frac{(\lambda^k,\mu^k)}{\|(\lambda^k,\mu^k)\|}=(\hat\lambda,\hat\mu), \qquad \|(\hat\lambda,\hat\mu)\|=1.
\end{equation}
Since \(\mu^k\in\Rp^m\), for all \(k\in\N\), we obtain \(\hat\mu\in\Rp^m\).
Note that,  for every $k\in \N$, we have
\[
\grad L(p^k,\lambda^k,\mu^k) = \grad f(p^k)+\sum_{i=1}^s \lambda_i^k \grad h_i(p^k)+\sum_{j=1}^m \mu_j^k \grad g_j(p^k).
\]
Hence, dividing both sides of the above relation by
$\|(\lambda^k,\mu^k)\|$, transporting the resulting vectors to
$T_{\bar p}\mathbb{M}$, and passing to the limit along $K$, the first relation in  \eqref{eq:aux-multiplierssharphat}, statement~(i), together with
the fact that $(\|(\lambda^k,\mu^k)\|)_{k\in K}$ tends to $+\infty$, imply that
\begin{equation}\label{eq:aux-multiplier-relation0}
\sum_{i=1}^s\hat\lambda_i\grad h_i(\bar p) +\sum_{j=1}^m\hat\mu_j\grad g_j(\bar p)=0.
\end{equation}
Now, for any $j\notin {\cal A}_{+}({\bar p})$, the statement in (ii) implies that \( \lim_{\substack{k\in\N}}\mu_j^{k}=0\), which in turn implies that  \(\hat\mu_j=0\).
Therefore, \eqref{eq:aux-multiplier-relation0} implies that  \( \sum_{i=1}^s \hat\lambda_i \grad h_i(\bar p)
+\sum_{j\in {\cal A}_{+}({\bar p})} \hat\mu_j \grad g_j(\bar p)=0,\) which contradicts  the statement in (iii) that \(\bar p\) satisfies the Riemannian GMFCQ.
Thus,
\((\lambda^{k},\mu^{k})_{k\in\N}\) is bounded, completing the proof of the lemma.
\end{proof}

We close this section by emphasizing the role of the Riemannian GMFCQ.
This condition is formulated intrinsically in the tangent space and rules out nonzero abnormal multiplier relations involving the equality gradients and the gradients of the inequalities that are nonnegative at the reference point.
Because it may be imposed at infeasible points, it is particularly suited to augmented Lagrangian sequences.
In the convergence analysis, it is used to derive boundedness of the effective multipliers from approximate Riemannian Lagrangian stationarity and asymptotic complementarity.
The penalty update mechanism then yields feasibility of accumulation points and the KKT conditions for Problem~\eqref{eq:PNL}.
For related intrinsic constraint qualifications, see \cite{andreani2024, BergmannHerzog2019,Yamakawa2022}.

\section{Augmented Lagrangian method with  sharp Lagrangian function} \label{sec:sharp-motivation}
This section introduces the sharp nonsmooth model that motivates our augmented Lagrangian  model.
The goal is to isolate the mechanism behind exact \(\ell_1\)-type augmented Lagrangians and their support-function representation.
In particular, the sharp  model generates effective multipliers through its subdifferential structure, so that approximate stationarity can be written in classical Lagrangian form.
A basic exact-penalty model for Problem~\eqref{eq:PNL} is given by 
\begin{equation}\label{eq:l1-basic-penalty}
E(p;\rho,\sigma) := f(p) + \sum_{i=1}^s \rho_i\abs{h_i(p)} + \sum_{j=1}^m \sigma_j\bigl(g_j(p)+\abs{g_j(p)}\bigr),
\end{equation}
where \(\rho\in\Rpp^s\) and \(\sigma\in\Rpp^m\).
Notice that $g_j(p)+\abs{g_j(p)}=2\max\{0,g_j(p)\}$.
Whenever the scalar terms in \eqref{eq:l1-basic-penalty} are differentiable at \(p\), the gradient of \(E\) can be written in the Lagrangian form \eqref{eq:grad-lagrangian}, with effective multipliers
\[
\lambda_i^+ = \rho_i\operatorname{sign}(h_i(p)), \qquad \mu_j^+ = \sigma_j\bigl(1+\operatorname{sign}(g_j(p))\bigr).
\]
At nondifferentiable points, the same interpretation holds with the multivalued sign convention fixed in the preliminaries.
Thus \(\lambda_i^+\in[-\rho_i,\rho_i]\) when \(h_i(p)=0\), while \(\mu_j^+\in[0,2\sigma_j]\) when \(g_j(p)=0\).
Hence the multiplier associated with an inequality constraint is always nonnegative.
This observation is the basic principle behind the constructions below, namely,  the augmented subproblem should be analyzed through the multipliers generated by differentiating, or subdifferentiating, the model with respect to the constraint values.
The model \eqref{eq:l1-basic-penalty} is centered at the origin in multiplier space.
A shifted construction is obtained by allowing the admissible multiplier ranges to depend on current multiplier estimates, leading to the sharp Lagrangian model considered below; see also \cite[Example~11.58, pp.~521--522]{rockafellar1998variational}.
Given \(\bar\lambda\in\R^s\), \(\bar\mu\in\Rp^m\), \(\rho\in\Rpp^s\), and \(\sigma\in\Rpp^m\), define the intervals 
\[
I_i(\bar\lambda,\rho):= [\bar\lambda_i-(|{\bar\lambda_i}|+\rho_i), \bar\lambda_i+(|{\bar\lambda_i}|+\rho_i)], \qquad \qquad J_j(\bar\mu,\sigma):= [0,2(\bar\mu_j+\sigma_j)].
\]
The interval \(I_i(\bar\lambda,\rho)\) is a safeguarded shifted multiplier interval for equality constraints, centered at the current estimate \(\bar\lambda_i\), with effective radius \(\abs{\bar\lambda_i}+\rho_i\), so that \(\rho_i\) is the positive safeguard margin beyond \(\abs{\bar\lambda_i}\) rather than the full radius.
This safeguard prevents sign cancellation and will be useful in the feasibility-recovery arguments.
For inequality constraints, the admissible multipliers must belong to the set  \(\Rp\).
Thus, instead of using a symmetric interval around \(\bar\mu_j\), we use a one-sided multiplier interval contained in \(\Rp\).
The endpoint \(2(\bar\mu_j+\sigma_j)\) is determined by the one-sided scale \(\bar\mu_j+\sigma_j\), with \(\sigma_j\) acting as a positive penalty parameter updated according to the constraint residual.
Therefore, for given  \(\bar\lambda\in\R^s\), \(\bar\mu\in\Rp^m\), \(\rho\in\Rpp^s\), and \(\sigma\in\Rpp^m\), the  corresponding sharp model  $\bbL^{\ell_1}(\cdot,\bar\lambda,\bar\mu,\rho,\sigma) :{\mathbb M}\to\R$ is
\begin{equation}\label{eq:sharp-rw-support}
\bbL^{\ell_1}(p,\bar\lambda,\bar\mu,\rho,\sigma) := f(p) + \sum_{i=1}^s \max_{\xi_i\in I_i(\bar\lambda,\rho)} \xi_i h_i(p) + \sum_{j=1}^m \max_{\eta_j\in J_j(\bar\mu,\sigma)} \eta_j g_j(p).
\end{equation}
It can be seen that, for every \(t\in\R\), we have \(\max_{\eta_j\in J_j(\bar\mu,\sigma)} \eta_j t =   2(\bar\mu_j+\sigma_j)t_+ = (\bar\mu_j+\sigma_j)(t+\abs{t})\).
Hence the inequality support block both respects the nonnegativity of inequality multipliers and produces a sharp exact \(\ell_1\)-type contribution for violated inequalities.
In addition,  considering that  \(\max_{\xi_i\in I_i(\bar\lambda,\rho)}\xi_i t= \bar\lambda_i t+(|{\bar\lambda_i}|+\rho_i)\abs{t}\), for all \(t\in\R\), \eqref{eq:sharp-rw-support} can be written explicitly as
\begin{equation}\label{eq:sharp-rw-explicit}
\bbL^{\ell_1}(p,\bar\lambda,\bar\mu,\rho,\sigma)= f(p) + \sum_{i=1}^s \bigl[\bar\lambda_i h_i(p)+(|{\bar\lambda_i}|+\rho_i)|{h_i(p)}| \bigr]+\sum_{j=1}^m (\bar\mu_j+\sigma_j) \bigl(g_j(p)+|{g_j(p)}|\bigr).
\end{equation}

This representation displays the multiplier geometry of the sharp model, namely,  equality constraints generate signed multipliers in shifted intervals, whereas inequality constraints generate nonnegative multipliers.
With the multivalued sign convention, define
\begin{equation}\label{eq:sharp-effective-multipliers}
\lambda_i^+\in\bar\lambda_i+\bigl(|\bar\lambda_i|+\rho_i\bigr)\operatorname{sign}(h_i(p)), \qquad \mu_j^+\in(\bar\mu_j+\sigma_j)\bigl(1+\operatorname{sign}(g_j(p))\bigr).
\end{equation}
In particular, \(\mu^+\in\Rp^m\).
Let \(\partial_C\) denote the Riemannian Clarke subdifferential with respect to the primal variable.

\begin{proposition}\label{prop:sharp-subdiff-compatibility}
For every \(p\in {\mathbb M} \), \(\bar\lambda\in\R^s\), \(\bar\mu\in\Rp^m\), \(\rho\in\Rpp^s\), and \(\sigma\in\Rpp^m\),
\begin{equation}\label{eq:sharp-subdiff-compatibility}
\partial_C\bbL^{\ell_1}(p,\bar\lambda,\bar\mu,\rho,\sigma) = \Bigl\{\grad L(p,\lambda^+,\mu^+): (\lambda^+,\mu^+)\text{ satisfies }\eqref{eq:sharp-effective-multipliers}\Bigr\}.
\end{equation}
\end{proposition}
\begin{proof}
The Euclidean Clarke calculus used below applies in a smooth local chart, with the resulting covectors pulled back to \(T_p^*{\mathbb M}\) and identified with tangent vectors through the Riemannian metric.
Each scalar block in \eqref{eq:sharp-rw-support} is the maximum of a compact family of  continuously differentiable functions.
The Clarke subdifferential of such a block is the convex hull of the gradients corresponding to its active maximizers.
For an equality block, the active maximizer is the right endpoint of \(I_i(\bar\lambda,\rho)\) when \(h_i(p)>0\), the left endpoint when \(h_i(p)<0\), and the entire interval when \(h_i(p)=0\).
This gives the first inclusion in \eqref{eq:sharp-effective-multipliers}.
The inequality block is analogous, with active multipliers in \(J_j(\bar\mu,\sigma)\), and gives the second inclusion.
Each support-function block is the maximum of two continuously differentiable functions and is therefore Clarke regular; see \cite[Proposition~2.3.12]{Clarke1990}. Hence, the exact Clarke sum rule for regular locally Lipschitz functions \cite[Proposition~2.3.3, Corollaries~2--3]{Clarke1990} applies. Summing the block subdifferentials and using \eqref{eq:grad-lagrangian} yields \eqref{eq:sharp-subdiff-compatibility}.
\end{proof}
Consequently, approximate Clarke stationarity of the sharp model can be represented in classical Riemannian Lagrangian form with effective multipliers satisfying the KKT sign convention.
The following algorithm records the nonsmooth template suggested by \eqref{eq:sharp-rw-support}.

\begin{algorithm}[H]
\caption{Sharp Lagrangian algorithm}\label{Alg:sharp-RW-prototype}
{\scriptsize
\begin{description}[leftmargin=1.8cm,style=nextline]

\item[Step 0.] \emph{Initialization.}
Choose \(0<\beta<1\) and \(\gamma>1\), an initial point \(p^0\in {\mathbb M} \), initial subproblem multiplier estimates \(\bar\lambda^1\in\R^s\) and \(\bar\mu^1\in\Rp^m\), initial penalty parameters  \(\rho^1\in\Rpp^s\) and \(\sigma^1\in\Rpp^m\), and tolerances \((\varepsilon_k)_{k\in\N}\subset\Rp\) such that \(\lim_{k\longrightarrow+\infty}\varepsilon_k=0\).
Set \(k:=1\).

\item[Step 1.] \emph{Solve the sharp Lagrangian subproblem.}
Compute, if possible, \(p^k\in {\mathbb M} \) and \(w^k\in \partial_C \bbL^{\ell_1} (p^k,\bar\lambda^k,\bar\mu^k,\rho^k,\sigma^k)\) such that 
\begin{equation}\label{eq:sharp-alg-step1}
\|w^k\|\leq \varepsilon_k.
\end{equation}
If such a point cannot be computed, stop and declare failure.

\item[Step 2.] \emph{Update the effective multipliers.}
In view of Proposition~\ref{prop:sharp-subdiff-compatibility}, choose effective multipliers  \(\lambda^k\in\R^s\) and \(\mu^k\in\Rp^m\) such that \(w^k=\grad L(p^k,\lambda^k,\mu^k)\) and
\begin{equation}\label{eq:sharp-alg-step2}
\lambda_i^k\in\bar\lambda_i^k+\bigl(|\bar\lambda_i^k|+\rho_i^k\bigr)\operatorname{sign}(h_i(p^k)), \quad i=1,\ldots,s, \qquad \mu_j^k\in(\bar\mu_j^k+\sigma_j^k)\bigl(1+\operatorname{sign}(g_j(p^k))\bigr), \quad j=1,\ldots,m.
\end{equation}

\item[Step 3.] \emph{Update the subproblem multiplier estimates.}
Choose  \(\bar\lambda^{k+1}\in\R^s\) and \(\bar\mu^{k+1}\in\Rp^m\)  according to a prescribed multiplier-update rule.

\item[Step 4.] \emph{Update the penalty parameters.}
Compute \(\rho^{k+1}\in\Rpp^s\) and
\(\sigma^{k+1}\in\Rpp^m\) with their components satisfying:
\begin{equation}
\label{eq:penalty-param} \rho_i^{k+1}:=
\begin{cases}
\rho_i^k, & k=1 \text{ or } |h_i(p^k)|\leq \beta |h_i(p^{k-1})|,\\
\gamma\rho_i^k, &{\text{otherwise}},
\end{cases}
\quad \sigma_j^{k+1}:=
\begin{cases}
\sigma_j^k, & k=1 \text{ or } [g_j(p^k)]_+\leq \beta [g_j(p^{k-1})]_+,\\
\gamma\sigma_j^k, & {\text{otherwise}},
\end{cases}
\end{equation} 
 for \( i=1,\ldots,s\) and  \(j=1,\ldots,m\).

\item[Step 5.] \emph{Start  a new iteration.}
Set \(k:=k+1\) and return to Step~1.

\end{description}
}
\end{algorithm}

We make some observations about Algorithm~\ref{Alg:sharp-RW-prototype}.
Step~1 computes an approximately Clarke-stationary point of the sharp  Lagrangian, and Step~2 selects effective multipliers that represent the resulting subgradient in classical Lagrangian form.
Step~3 is intentionally generic because the convergence analysis does not require a specific reference-multiplier update.
Two natural choices are the {\it classical update}
\begin{equation}\label{eq:smooth-mult-l1-classical-update}
\bar\lambda^{k+1}:=\lambda^k, \qquad \bar\mu^{k+1}:=\mu^k,
\end{equation}
and a {\it safeguarded update} satisfying
\begin{equation}\label{eq:sharp-safeguarded-multiplier-update}
\bar\lambda^{k+1}\in[\lambda_{\min},\lambda_{\max}]^s, \qquad \bar\mu^{k+1}\in[0,\mu_{\max}]^m,
\end{equation}
where \(\lambda_{\min}<\lambda_{\max}\) and \(\mu_{\max}>0\).
In either case, \(\lambda^k\) and \(\mu^k\) remain the effective multipliers generated by the current sharp Lagrangian subproblem.
The vectors \(\rho^k\) and \(\sigma^k\) are penalty-parameter vectors of the sharp Lagrangian model, updated according to the constraint residuals.
Together with the multiplier estimates \(\bar\lambda^k\) and \(\bar\mu^k\), they determine the equality interval radii \( |\bar\lambda_i^k|+\rho_i^k\) and the inequality interval scales \(\bar\mu_j^k+\sigma_j^k\), which are the coefficients of the corresponding absolute-value terms in the sharp Lagrangian model.
Indeed, by \eqref{eq:sharp-alg-step2}, for every \(i=1,\ldots,s\) and \(j=1,\ldots,m\),
\begin{equation}
\label{eq:sharp-penalty-lower-bounds} h_i(p^k)\neq0 \quad\text{implies}\quad |\lambda_i^k|\geq \rho_i^k, \qquad g_j(p^k)>0 \quad\text{implies}\quad \mu_j^k\geq 2\sigma_j^k .
\end{equation}
Thus, together with the penalty-parameter update in \eqref{eq:penalty-param}, persistent constraint violation forces unboundedness of the corresponding effective multiplier component.
\subsection{Convergence  analysis of the sharp Lagrangian algorithm} \label{subsec:sharp-convergence-mechanism}

We now analyze the limiting behavior of the sharp Lagrangian algorithm under the residual-based penalty update \eqref{eq:penalty-param}, allowing either classical or safeguarded reference-multiplier updates.
By \eqref{eq:sharp-penalty-lower-bounds}, persistent constraint violation forces the corresponding effective multiplier to become unbounded.
Combined with the Riemannian GMFCQ, this mechanism excludes infeasible accumulation points and yields KKT convergence.

\begin{lemma}\label{lem:sharp-bounded-multipliers}
Assume that Algorithm~\ref{Alg:sharp-RW-prototype} generates an infinite sequence \((p^k)_{k\in\N}\).
Then, the following relations hold: \(\lim_{k\to+\infty}\|\grad L(p^k,\lambda^k,\mu^k)\|=0\)  and \(\mu^k\in\Rp^m,\) for all \(k\in\N.\)
Furthermore, let  an infinite subset \(K\subset\N\) be such that  $(p^k)_{k\in K}$ converges to some \(\bar p\) that  satisfies the Riemannian GMFCQ.
Then, the subsequence \((\lambda^k,\mu^k)_{k\in K}\) is bounded.
Additionally, there exists $k_0\in \N$ such that $\mu_j^k=0$ for all $k\geq k_0$, $k\in K$ and  for every \(j\notin\calA_+(\bar p)\). 

\end{lemma}
\begin{proof}
By \eqref{eq:sharp-alg-step1}, \eqref{eq:sharp-alg-step2}, and Proposition~\ref{prop:sharp-subdiff-compatibility}, we have \(\|\grad L(p^k,\lambda^k,\mu^k)\|\leq\varepsilon_k\) and \(\mu^k\in\Rp^m,\) for all  \(k\in\N.\)
Since \(\lim_{k\to+\infty}\varepsilon_k=0\), the stationarity residual converges to zero.
Now, let \(K\subset\N\) be infinite and suppose that \(\lim_{k\in K}p^k=\bar p\), where \(\bar p\) satisfies the Riemannian GMFCQ.
Let  $j\notin\calA_+(\bar p)$, i.e.,  \(g_j(\bar p)<0\).
Since  \(\lim_{k\in K}p^k=\bar p\) and $g_j$ is a continuous function,  there exists $k_j\in \N$ such that \(g_j(p^k)<0\) for all $ k\geq k_j$, \(k\in K\).
In particular, $\operatorname{sign}(g_j(p^k))=-1$ for all $ k\geq k_j$, \(k\in K\).
Thus, the second inclusion in \eqref{eq:sharp-alg-step2} implies that $\mu_j^k=(\bar\mu_j^k+\sigma_j^k)\bigl(1+\operatorname{sign}(g_j(p^k))\bigr)=0$ for all $ k\geq k_j$, \(k\in K\).
Therefore, the assumptions of Lemma~\ref{lem:basic-abstract} hold, and then  \((\lambda^k,\mu^k)_{k\in K}\) is bounded.
The last statement of the lemma follows by defining $k_0:=\max\bigl(\{1\}\cup\{k_j:j\notin\calA_+(\bar p)\}\bigr)$, where $k_j$ is as defined above.
\end{proof}

The next lemma records the residual-detection mechanism of Step~4 and its consequence for feasibility, namely,  boundedness of a subsequence of  effective multipliers approximations forces asymptotic  feasibility. 
\begin{lemma}\label{lem:sharp-persistent-violation}
Assume that Algorithm~\ref{Alg:sharp-RW-prototype} generates an infinite sequence \((p^k)_{k\in\N}\) and let the effective multipliers sequence \((\lambda^k,\mu^k)_{k\in\N}\) be  as in  \eqref{eq:sharp-alg-step2}.
Then,  the following assertions hold:
\begin{enumerate}
\item[a)] For every \(i\in\{1,\ldots,s\}\) and every infinite subset \(K_i\subset\N\), if \((\lambda_i^k)_{k\in K_i}\) is bounded, then \(\lim_{k\in K_i}h_i(p^k)=0\).

\item[b)] For every  $j\in\{1,\ldots,m\}$ and every infinite subset \(K_j\subset\N\), if  \((\mu_j^k)_{k\in K_j}\) is bounded, then \(\lim_{k\in K_j}[g_j(p^k)]_+= 0\).

\item [c)] For every infinite subset \(K\subset\N\), if \(\lim_{k\in K}p^k=\bar p\) for some \(\bar p\in {\mathbb M} \), and \((\lambda^k,\mu^k)_{k\in K}\) is bounded, then \(\bar p\in\Omega\). 
\end{enumerate}
\end{lemma}

\begin{proof}
a) Assume, by contradiction, that there exist
\(i\in\{1,\ldots,s\}\) and a subsequence $(p^k,\lambda^k_i)_{k\in K_i}$ such that \((\lambda_i^k)_{k\in K_i}\) is bounded and 
$\limsup_{k\in K_i}|h_i(p^k)|>0.$
We first prove that the penalty parameter sequence $(\rho_i^ k)_{k\in\N}$ increases to $+\infty$.
Indeed, note that if the parameter \(\rho_i^k\) is increased only finitely many times, it follows from Step~4 of Algorithm~1 that  there exists
\(k_0\in\N\) such that \( |h_i(p^k)|\leq \beta |h_i(p^{k-1})|\), for every \(k\geq k_0\).
Hence, by induction, we conclude that \(|h_i(p^k)| \leq  \beta^{k-k_0}|h_i(p^{k_0})|\),  for all  \(k\geq k_0\), which implies that \(\lim_{k\to+\infty}|h_i(p^k)|=0\), which contradicts the fact that $\limsup_{k\in K_i}|h_i(p^k)|>0.$ Therefore,  we conclude that  \(\rho_i^k\) is increased infinitely many times.
Therefore, the update rule for \(\rho_i^k\) implies that $\lim_{k\to\infty}\rho_i^k=+\infty.$ Now, note that if \(h_i(p^k)>0\), then \eqref{eq:sharp-alg-step2} implies that \(\lambda_i^k =  \bar\lambda_i^k+|\bar\lambda_i^k|+\rho_i^k \geq \rho_i^k\), whereas, if \(h_i(p^k)<0\), then we have  \(\lambda_i^k=\bar\lambda_i^k-|\bar\lambda_i^k|-\rho_i^k \leq -\rho_i^k.\)
Thus, we obtain that
\begin{equation}\label{eq:lambda>rho}
|\lambda_i^k|\geq \rho_i^k \qquad \text{whenever } h_i(p^k)\neq0.
\end{equation}
Since \(\limsup_{k\in K_i}|h_i(p^k)|>0\), there exists an infinite subset
\(\hat K_i\) of \(K_i\) such that \(h_i(p^k)\neq 0\) for all
\(k\in\hat K_i\).
Since $\lim_{k\to\infty}\rho_i^k=+\infty$,  \eqref{eq:lambda>rho}  implies that \(\lim_{k\in \hat K_i}|\lambda_i^k|=+\infty\), contradicting
the assumption that \((\lambda_i^k)_{k\in K_i}\) is bounded.

b) The proof of this statement is similar to that  in a).
Indeed, assume by contradiction that there exist
\(j\in\{1,\ldots,m\}\) and a subsequence $(p^k,\mu^k_j)_{k\in K_j}$ such that \((\mu_j^k)_{k\in K_j}\) is bounded and 
$
        \limsup_{k\in K_j}[g_j(p^k)]_+>0.
$
If the parameter \(\sigma_j^k\) is increased only finitely many times, then Step~4 of Algorithm~1  implies that there exists $k_0\in \N$ such that \([g_j(p^k)]_+ \leq \beta [g_j(p^{k-1})]_+\), for all $k\geq k_0$.
Hence,  \(\lim_{k\to+\infty}[g_j(p^k)]_+=0\), which is a contradiction.
Thus \(\sigma_j^k\) is increased infinitely many times.
The update rule of \(\sigma_j^k\)  implies that $\lim_{k\to\infty}\sigma_j^k=+\infty.$ Now,  the multiplier update rule \eqref{eq:sharp-alg-step2} implies that, whenever \(g_j(p^k)>0\), we have
$\mu_j^k=2(\bar\mu_j^k+\sigma_j^k)\ge 2\sigma_j^k.$
Furthermore, the condition
\(\limsup_{k\in K_j}[g_j(p^k)]_+>0\) implies that there exists an infinite subset
\(\hat K_j\subset K_j\) such that \(g_j(p^k)>0\) for all \(k\in\hat K_j\).
Hence,  we have $\mu_j^k\ge 2\sigma_j^k$ for all $k\in \hat K_j$, which implies that 
\((\mu_j^k)_{k\in\hat K_j}\) tends to $+\infty$, contradicting the assumption that \((\mu_j^k)_{k\in K_j}\) is bounded. 

c) Assume that \(\lim_{k\in K}p^k=\bar p\) and that \((\lambda^k,\mu^k)_{k\in K}\) is bounded.
Then it follows from items a) and b), respectively,  that \(\lim_{k\in K}h_i(p^k)=0\) and \(\lim_{k\in K}[g_j(p^k)]_+=0\), for all \(i=1,\ldots,s\), and \(j=1,\ldots,m\).
Hence, since \(h\) and \(g\) are continuous, we obtain \(h_i(\bar p)=0\) and \([g_j(\bar p)]_+=0\), for all \(i=1,\ldots,s\), and \(j=1,\ldots,m\).
Therefore,  \(h(\bar p)=0\) and \(g(\bar p)\leq0\), which means  that  
\(\bar p\in\Omega\).
\end{proof}

We can now combine multiplier boundedness with the residual-detection property.
Riemannian GMFCQ prevents the effective multipliers from becoming unbounded, and Lemma~\ref{lem:sharp-persistent-violation} converts their boundedness into feasibility.

\begin{theorem}\label{thm:sharp-kkt-convergence}
Let \((p^k,\lambda^k,\mu^k)_{k\in\N}\) be generated by Algorithm~\ref{Alg:sharp-RW-prototype}.
Let an infinite subset $K\subset \N$ be such that \((p^k)_{k\in K}\) converges to some \(\bar p\) that satisfies the Riemannian GMFCQ.
Then, \((\lambda^k,\mu^k)_{k\in K}\) is bounded, \(\bar p\in\Omega\), and every accumulation point of \((\lambda^k,\mu^k)_{k\in K}\) is a Lagrange multiplier for Problem~\eqref{eq:PNL} associated with \(\bar p\).
Consequently,  \(\bar p\) is a KKT point of Problem~\eqref{eq:PNL}. 
\end{theorem}
\begin{proof}
Lemma~\ref{lem:sharp-bounded-multipliers} implies that \((\lambda^k,\mu^k)_{k\in K}\) is bounded, \(\lim_{k\in K}\|\grad L(p^k,\lambda^k,\mu^k)\|=0,\) and that there exists $k_0\in \N$ such that $\mu_j^k=0$ for all $k\geq k_0$, $k\in K$ and  for every \(j\notin\calA_+(\bar p)\).
Now,  Lemma~\ref{lem:sharp-persistent-violation}{\rm(c)} then yields \(\bar p\in\Omega\).
Let \((\bar\lambda,\bar\mu)\) be an accumulation point of \((\lambda^k,\mu^k)_{k\in K}\).
There exists an infinite subset \(\hat K\subset K\) such that \(\lim_{k\in\hat K}(\lambda^k,\mu^k)=(\bar\lambda,\bar\mu).\)
Since \(\mu^k\in\Rp^m\), we have \(\bar\mu\in\Rp^m\).
Moreover,  \(\grad L(\bar p,\bar\lambda,\bar\mu)=\lim_{k\in \hat K} \grad L(p^k,\lambda^k,\mu^k)=0.\)
Let \(j\notin\calA(\bar p)\).
Since \(\bar p\in\Omega\), we have \(g_j(\bar p)<0\), i.e., \(j\notin\calA_+(\bar p)\).
Thus, we have  $\mu_j^k=0$ for all $k\geq k_0$, $k\in \hat K$, which in turn implies that \(\bar\mu_j=0\).
Therefore, we conclude that \(\bar\mu_jg_j(\bar p)=0,\) for all \(j=1,\ldots,m.\)
Thus \((\bar\lambda,\bar\mu)\) is a Lagrange multiplier associated with \(\bar p\), which implies that  \(\bar p\) is a KKT point.
\end{proof}

The convergence statements are conditional on the generation of an infinite sequence and the existence of an accumulation point satisfying the Riemannian GMFCQ; neither solvability of every subproblem nor existence of such an accumulation point is asserted. The analysis above shows that approximate stationarity of the sharp Lagrangian model generates effective multipliers with the correct sign structure, while the penalty updates rule out persistent constraint violation.
Under the Riemannian GMFCQ, this yields feasibility and the KKT conditions at accumulation points.
The smooth models introduced in the next section preserve this multiplier mechanism through differentiable constraint blocks, thereby avoiding nonsmooth subproblems on the manifold.

\section{Admissible \texorpdfstring{$\ell_1$}{l1}-smoothing functions}\label{subsec:smoothingfunctions}

The sharp Lagrangian model of Section~\ref{sec:sharp-motivation} identifies the multiplier mechanism that will be retained in the differentiable constructions.
In particular, the derivatives of the scalar penalty blocks should generate effective multipliers satisfying the KKT sign convention, so that approximate stationarity of the augmented subproblem can be written in classical Lagrangian form.
We therefore begin by introducing a class of one-dimensional smoothing functions suitable for approximating the mappings \(t\mapsto |t|\), \(t\mapsto t+|t|\), and \(t\mapsto t_+:=\max\{t,0\}\).

\begin{definition}\label{def:l1-smoothing-function}
A function \(\chi:\R\to(-1,1)\) is called an admissible \(\ell_1\)-smoothing function if it is continuous, nondecreasing and the following conditions hold: \(\chi(0)=0\), \(t\chi(t)>0\) for every \(t\neq0\), \(\lim_{t\to+\infty}\chi(t)=1\), and \(\lim_{t\to-\infty}\chi(t)=-1\).
Given \(q\geq1\), an admissible \(\ell_1\)-smoothing function is said to satisfy a one-sided estimate of order \(q\) if there exists \(C_{\chi,q}>0\) such that
\begin{equation}\label{def:q-decay}
1+\chi(-t)\leq\frac{C_{\chi,q}}{1+t^q},\qquad t\geq0.
\end{equation}
\end{definition}
Note that \eqref{def:q-decay} is an asymptotic condition which implies that the function $1+\chi(-t)$ approaches~$0$ at least as fast as  the function $C_{\chi,q}/(1+t^q)$, as $t \to +\infty$.
Indeed, for any $t\in [0,\bar t]$ for some $\bar t>0$, we clearly have, in view of the properties of $\chi$, that  
$$
1+\chi(-t)\leq 1 \leq \frac{1+\bar t^q}{1+t^q}.
$$
Hence,  \eqref{def:q-decay} always  holds in the interval $[0,\bar t]$ with $C_{\chi,q}=1+\bar t^q$. 

Given an admissible \(\ell_1\)-smoothing function \(\chi\), define
\begin{equation}\label{eq:defph}
\Phi(t):=\int_0^t\chi(s)\,ds, \qquad \Psi(t):=t+\Phi(t), \qquad t\in\R.
\end{equation}
For \(\tau,\theta>0\), consider the scaled functions
\begin{equation}\label{def:phi-tau}
\phi_\tau(t):=\frac{1}{\tau}\Phi(\tau t), \qquad \psi_\theta(t):=\frac{1}{\theta}\Psi(\theta t) =t+\frac{1}{\theta}\Phi(\theta t), \qquad \psi_\theta^+(t):=\frac{1}{2}\psi_\theta(t).
\end{equation}
These functions are continuously differentiable and satisfy
\begin{equation}\label{def:psitau'}
\phi_\tau'(t)=\chi(\tau t), \qquad \psi_\theta'(t)=1+\chi(\theta t), \qquad (\psi_\theta^+)'(t)=\frac{1}{2}\bigl(1+\chi(\theta t)\bigr).
\end{equation}
Since \(-1<\chi(t)<1\), we have \(0<(\psi_\theta^+)'(t)<1\) and \(0<\psi_\theta'(t)<2,\) for all \(t\in\R\).
Moreover, the sign condition in Definition~\ref{def:l1-smoothing-function} implies that \(\phi_\tau'(t)\) has the sign of \(t\).
For every fixed \(t\in\R\), we have  \(\lim_{\tau\to+\infty}\phi_\tau(t)=|t|,\)  \(\lim_{\theta\to+\infty}\psi_\theta(t)=t+|t|,\) and \(\lim_{\theta\to+\infty}\psi_\theta^+(t)=t_+.\)
In addition,
\(\lim_{\tau\to+\infty}\phi_\tau'(t)=\operatorname{sign}(t)\) for \(t\neq0\), while \(\phi_\tau'(0)=0\) for every \(\tau>0\).
Hence,  the function \(\phi_\tau'\) can be used to  generate signed effective multipliers for equality constraints, whereas \(\psi_\theta'\) and \((\psi_\theta^+)'\) can be used to generate nonnegative effective multipliers for inequality constraints.

We next present representative admissible smoothing functions and verify the condition \eqref{def:q-decay} required in the convergence analysis.
Functions of this type occur frequently in smoothing and exact-penalty methods; see, for example, \cite{Mangasarian195,chen1996class,Gonzaga2003,Saheya2018,Sahiner2016}.

\begin{example}\label{ex:chi-r}
For \(r\geq2\), define the  function \({\chi_r}:\R\to(-1,1)\) as \( \chi_r(0)=0\) and 
\[
\chi_r(t):= \frac{\operatorname{sign}(t)|t|^{r-1}}{(1+|t|^r)^{(r-1)/r}}, \qquad t\neq 0.
\]
Then \(\chi_r\) is an admissible \(\ell_1\)-smoothing function.
The corresponding functions in \eqref{eq:defph} are given by 
\[
\Phi_r(t)=(1+|t|^r)^{1/r}-1, \qquad \Psi_r(t)=t+(1+|t|^r)^{1/r}-1.
\]
 Indeed, \(\Phi_r(0)=0\) and \(\Phi_r'(t)=\chi_r(t)\) for every \(t\in\R\).
We now verify  condition \eqref{def:q-decay}.
For \(t>0\), let
\(a:=(r-1)/r\).
Since \((1+t^r)^a=t^{r-1}(1+t^{-r})^a\), we have
\[
1+\chi_r(-t) = 1-\frac{1}{(1+t^{-r})^a} = \int_0^{t^{-r}}a(1+s)^{-a-1}\,ds \leq \frac{r-1}{r}\,t^{-r}.
\]
For \(t\geq1\), the right-hand side is bounded above by \(2/(1+t^r)\), whereas for \(0\leq t\leq1\), \(1+\chi_r(-t)\leq1\leq2/(1+t^r)\).
Consequently,
\(\chi_r\) satisfies \eqref{def:q-decay} with power \(q=r\) and \(C_{\chi_r,r}=2\).
The case \(r=2\) gives the hyperbolic smoothing \(  \chi_2(t)=\frac{t}{\sqrt{1+t^2}},\) and  \(\Phi_2(t)=\sqrt{1+t^2}-1.\)
In this case, we have 
\[
1+\chi_2(-t) = \frac{1} {\sqrt{1+t^2}\bigl(\sqrt{1+t^2}+t\bigr)} \leq \frac{1}{1+t^2}, \qquad t\geq0,
\]
so that \eqref{def:q-decay} holds with power \(q=2\) and
\(C_{\chi_2,2}=1\).
\end{example}

The next family is obtained from the probability-density construction of~\cite[Section~2]{chen1996class}.

\begin{example}\label{ex:density}
Let \(\nu\geq1\) and consider the even probability density function 
\[
\varrho_\nu(t):= \frac{a_\nu}{(1+t^2)^\nu}, \qquad t\in\R,
\]
where \(a_\nu>0\) is chosen so that \(\int_{\R}\varrho_\nu(t)\,dt=1\).
Define \(\chi_\nu(t):=2\int_0^t\varrho_\nu(s)\,ds.\)
Since \(\varrho_\nu\) is positive, even, and smooth, the function \(\chi_\nu\) is odd, strictly increasing, satisfies \(\chi_\nu(0)=0\), and has limits \(-1\) and \(1\) at \(-\infty\) and \(+\infty\), respectively.
Hence, \(\chi_\nu\) is an admissible \(\ell_1\)-smoothing function.
For \(\nu=1\) and \(\nu=2\), respectively, the construction gives
\[
\chi_1(t)=\tfrac{2}{\pi}\arctan(t), \qquad \chi_2(t)=\tfrac{2}{\pi} \big(\arctan(t)+\tfrac{t}{1+t^2}\big),
\]
with associated primitives given by  
\[
\Phi_1(t)=\tfrac{2}{\pi} \left(t\arctan(t)-\tfrac{1}{2}\log(1+t^2)\right), \qquad \Phi_2(t)=\tfrac{2}{\pi}t\arctan(t).
\]
For \(t>0\), the identity \(\arctan(t)+\arctan(1/t)=\pi/2\) gives \(1+\chi_1(-t)=(2/\pi)\arctan(1/t)\leq2/(\pi t).\)
Hence, \(1+\chi_1(-t)\leq2/(1+t)\), for \(t\geq1\).
For \(0\leq t\leq1\), we simply use \(1+\chi_1(-t)\leq1\leq2/(1+t).\)
Therefore, we have \(1+\chi_1(-t)\leq 2/(1+t),\) for all \(t\geq0,\) so that \(\chi_1\) satisfies \eqref{def:q-decay} with power \(q=1\) and \(C_{\chi_1,1}=2\).
For the second function, set 
\(F(x):=\arctan(x)-x/(1+x^2),\) for all  \(x\geq0.\)
Since \(F(0)=0\) and \(F'(x)=2[x/(1+x^2)]^2\leq2x^2,\) we obtain \(F(x)\leq 2x^3/3\).
It can be seen that the following identity holds  for \(t>0\): $1+\chi_2(-t) =  \frac{2}{\pi}F(1/t)$  and, consequently,  $1+\chi_2(-t)\leq \frac{4}{3\pi t^3}.$  For \(t\geq1\), this implies \(1+\chi_2(-t)\leq2/(1+t^2)\), while the same estimate follows for \(0\leq t\leq1\) from \(1+\chi_2(-t)\leq1\).
Hence \(\chi_2\) satisfies \eqref{def:q-decay} with power \(q=2\) and \(C_{\chi_2,2}=2\).
\end{example}

\begin{remark}\label{rem:density-smoothing-general}
More generally, let \(\varrho:\R\to(0,+\infty)\) be an even continuous probability density and define
\(
        \chi_\varrho(t):=2\int_0^t\varrho(s)\,ds.
\)
Then \(\chi_\varrho\) is an admissible \(\ell_1\)-smoothing function.
Moreover, for every \(t\geq0\), we have 
\(
        1+\chi_\varrho(-t)
        =
        1-\chi_\varrho(t)
        =
        2\int_t^{+\infty}\varrho(s)\,ds.
\)
Consequently, if there exist \(q\geq1\) and \(C_{\varrho,q}>0\) such that
\[
2\int_t^{+\infty}\varrho(s)\,ds \leq \frac{C_{\varrho,q}}{1+t^q}, \qquad t\geq0,
\]
then \(\chi_\varrho\) satisfies condition \eqref{def:q-decay} with power \(q\).
Thus, within this construction, condition \eqref{def:q-decay} is equivalent to a polynomial upper bound on the integral \(\int_t^{+\infty}\varrho(s) ds.\)
\end{remark}

\begin{example}\label{ex:logcosh}
Consider \(\chi(t):=\tanh t,\)  for all \(t\in\R\).
This function is continuous, strictly increasing, has the sign of its argument, and satisfies
\(\lim_{t\to\pm\infty}\chi(t)=\pm1\).
Hence it is an admissible \(\ell_1\)-smoothing function.
The associated functions in \eqref{eq:defph} are
\(\Phi(t)=\log(\cosh t)\) and \(\Psi(t)=t+\log(\cosh t).\)
Therefore, we have \(\phi_\tau(t)=\frac{1}{\tau}\log(\cosh(\tau t)),\) and \(\psi_\theta(t) =t+\frac{1}{\theta}\log(\cosh(\theta t)).\)
Moreover, we claim that $\chi(t)$ satisfies condition \eqref{def:q-decay} for every integer $q\geq 1$, with corresponding $C_{\chi, q}:=2\max\left\{1,\frac{q!}{2^q}\right\}$.
Indeed,  given an integer $q\ge1$,  it follows from  the Taylor expansion of the exponential
function that $e^{2t}\geq2^qt^q/q!$  for all $t\geq 0$.
Hence,
\[
1+\chi(-t)=1-\tanh t =\frac{2}{1+e^{2t}} \le \frac{2}{1+\frac{2^q}{q!}t^q}\leq \frac{2}{\min\{1,\frac{2^q}{q!}\}(1+t^q)}.
\]
Therefore, the claim easily follows from the above inequalities.
\end{example}

The preceding examples satisfy \eqref{def:q-decay} with \(q=1\) for the arctangent smoothing  function and \(q=2\) for the hyperbolic and rational-density smoothing functions, whereas the log-cosh (hyperbolic tangent) smoothing function satisfies  \eqref{def:q-decay} for any positive integer $q$.
Using a general exponent $q$ in the one-sided estimate \eqref{def:q-decay} allows all these cases to be covered by a unified convergence analysis.
\section{Smooth \texorpdfstring{$\ell_1$}{l1}-type augmented Lagrangian methods}\label{sec:smooth-l1}

In this section, we introduce and analyze two smooth intrinsic \(\ell_1\)-type augmented Lagrangians based on admissible \(\ell_1\)-smoothing functions.
Motivated by the sharp support-function model \eqref{eq:sharp-rw-support}--\eqref{eq:sharp-rw-explicit}, the shifted and multiplicative formulations preserve the effective-multiplier interpretation, so that approximate stationarity can be written in classical Riemannian Lagrangian form.
Both models, together with the classical \eqref{eq:smooth-mult-l1-classical-update} and safeguarded \eqref{eq:sharp-safeguarded-multiplier-update} reference-multiplier updates, are described and analyzed within a unified framework.

To encompass the two smooth constructions within a single formulation, introduce the parameter \(\delta\in\{0,1\}\).
Given \(\bar\lambda\in\R^s\), \(\bar\mu\in\Rp^m\),
\(\rho\in\Rpp^s\), \(\sigma\in\Rpp^m\), and
\(\tau,\theta>0\), define
\begin{equation}\label{eq:common-smoothing-scales}
\tau_{i,\delta} := \tau\bigl(|\bar\lambda_i|+\rho_i\bigr)^\delta, \qquad \theta_{j,\delta} := \theta\bigl(\bar\mu_j+\sigma_j\bigr)^\delta,
\end{equation}
for \(i=1,\ldots,s\), \(j=1,\ldots,m\).
Using the smooth functions defined in \eqref{def:phi-tau}, we introduce the following smooth \(\ell_1\)-type augmented Lagrangian:
\begin{equation}\label{eq:common-smooth-model}
\bbL^\delta_{\tau,\theta} (p,\bar\lambda,\bar\mu,\rho,\sigma) := f(p) +\sum_{i=1}^s \left[ \bar\lambda_i h_i(p) +\bigl(|\bar\lambda_i|+\rho_i\bigr) \phi_{\tau_{i,\delta}}\bigl(h_i(p)\bigr) \right] +\sum_{j=1}^m (\bar\mu_j+\sigma_j) \psi_{\theta_{j,\delta}}\bigl(g_j(p)\bigr).
\end{equation}

The following remark makes explicit the two specializations of \eqref{eq:common-smooth-model} corresponding to \(\delta=0\) and \(\delta=1\), and clarifies their relation with the sharp Lagrangian model.

\begin{remark}\label{rem:common-smooth-specializations}
The index \(\delta\) determines whether the multiplier-dependent scales also enter the arguments of the smoothing functions.
When \(\delta=0\), one has \(\tau_{i,0}=\tau\) and \(\theta_{j,0}=\theta\), so the factors \(|\bar\lambda_i|+\rho_i\) and \(\bar\mu_j+\sigma_j\) appear only as coefficients of the corresponding smoothing blocks.
In this case, model \eqref{eq:common-smooth-model} reduces to
\begin{equation}\label{eq:common-shifted-model}
\bbL^0_{\tau,\theta}(p,\bar\lambda,\bar\mu,\rho,\sigma) = f(p) +\sum_{i=1}^s \left[ \bar\lambda_i h_i(p) +\bigl(|\bar\lambda_i|+\rho_i\bigr) \phi_\tau\bigl(h_i(p)\bigr) \right] +\sum_{j=1}^m (\bar\mu_j+\sigma_j) \psi_\theta\bigl(g_j(p)\bigr).
\end{equation}
Since \(\psi_\theta=2\psi_\theta^+\), the model in \eqref{eq:common-shifted-model} is precisely the {\it smooth shifted \(\ell_1\)-type augmented Lagrangian} obtained by replacing the equality and inequality blocks of the sharp Lagrangian model \eqref{eq:sharp-rw-explicit} with the smooth approximations defined in \eqref{def:phi-tau}.

When \(\delta=1\), one has \(\tau_{i,1}=\tau\bigl(|\bar\lambda_i|+\rho_i\bigr)\) and \(\theta_{j,1}=\theta\bigl(\bar\mu_j+\sigma_j\bigr)\), so the multiplier-dependent scales appear both as coefficients and in the arguments of the smoothing functions.
In this case, model \eqref{eq:common-smooth-model} becomes
\begin{equation}\label{eq:common-multiplicative-model}
\bbL^1_{\tau,\theta}(p,\bar\lambda,\bar\mu,\rho,\sigma) = f(p) +\sum_{i=1}^s \left[ \bar\lambda_i h_i(p) +\bigl(|\bar\lambda_i|+\rho_i\bigr) \phi_{\tau_{i,1}}\bigl(h_i(p)\bigr) \right] +\sum_{j=1}^m (\bar\mu_j+\sigma_j) \psi_{\theta_{j,1}}\bigl(g_j(p)\bigr).
\end{equation}
By \eqref{def:phi-tau} and \eqref{eq:common-smoothing-scales}, for every \(t\in\R\),  we have 
\[
\bigl(|\bar\lambda_i|+\rho_i\bigr)\phi_{\tau_{i,1}}(t) = \frac{1}{\tau} \Phi\bigl(\tau(|\bar\lambda_i|+\rho_i)t\bigr), \qquad (\bar\mu_j+\sigma_j)\psi_{\theta_{j,1}}(t) = \frac{1}{\theta} \Psi\bigl(\theta(\bar\mu_j+\sigma_j)t\bigr),
\]
and hence \eqref{eq:common-multiplicative-model} can be written as 
$$
\bbL^1_{\tau,\theta}(p,\bar\lambda,\bar\mu,\rho,\sigma) = f(p) +\sum_{i=1}^s \left[ \bar\lambda_i h_i(p) +\frac{1}{\tau} \Phi\bigl(\tau(|\bar\lambda_i|+\rho_i) h_i(p)\bigr) \right] +\sum_{j=1}^m \frac{1}{\theta} \Psi\bigl(\theta(\bar\mu_j+\sigma_j)g_j(p)\bigr).
$$
The multiplier-dependent scales enter multiplicatively inside \(\Phi\) and \(\Psi\), and the model is accordingly referred to as the {\it smooth multiplicative \(\ell_1\)-type augmented Lagrangian}.
For the hyperbolic smoothing in Example~\ref{ex:chi-r}, its inequality block satisfies
\[
(\bar\mu_j+\sigma_j)\psi_{\theta(\bar\mu_j+\sigma_j)}(t) =(\bar\mu_j+\sigma_j)t +\sqrt{(\bar\mu_j+\sigma_j)^2t^2+\theta^{-2}} -\theta^{-1}.
\]
Thus, up to the additive constant \(-\theta^{-1}\) and a reparameterization, this block coincides with the hyperbolic augmented Lagrangian block studied in \cite{birgin2025global}, namely,  \(\theta\) plays the role of its smoothing parameter, while \(\bar\mu_j+\sigma_j\) is the corresponding penalty scale.
Since Algorithm~\ref{Alg:common-smooth} additionally updates \(\sigma_j\) through the residual test, the resulting scheme is an extension rather than exactly the classical hyperbolic algorithm.
\end{remark}

Differentiating \eqref{eq:common-smooth-model} with respect to the primal variable and using \eqref{def:psitau'}, we obtain the effective multipliers
\begin{equation}\label{eq:common-effective-multipliers}
\begin{aligned}
\lambda_i^+(p) &:= \bar\lambda_i +\bigl(|\bar\lambda_i|+\rho_i\bigr) \chi\bigl( \tau(|\bar\lambda_i|+\rho_i)^\delta h_i(p) \bigr),\\
\mu_j^+(p) &:= (\bar\mu_j+\sigma_j) \bigl[ 1+\chi\bigl( \theta(\bar\mu_j+\sigma_j)^\delta g_j(p) \bigr) \bigr],
\end{aligned}
\end{equation}
for \(i=1,\ldots,s\) and \(j=1,\ldots,m\).
Since
\(-1<\chi(t)<1\), \(\bar\mu_j\geq0\), and \(\sigma_j>0\), these
multipliers satisfy
\[
\bar\lambda_i-\bigl(|\bar\lambda_i|+\rho_i\bigr) < \lambda_i^+(p) < \bar\lambda_i+\bigl(|\bar\lambda_i|+\rho_i\bigr), \qquad 0<\mu_j^+(p)<2(\bar\mu_j+\sigma_j).
\]
In particular, \(\mu^+(p)\in\Rp^m\) for every \(p\in {\mathbb M} \).
It follows from \eqref{eq:grad-lagrangian}, \eqref{eq:common-smooth-model}, and
\eqref{eq:common-effective-multipliers} that 
\begin{equation}\label{eq:common-gradient-identity}
\grad\bbL^\delta_{\tau,\theta} (p,\bar\lambda,\bar\mu,\rho,\sigma)= \grad L\bigl(p,\lambda^+(p),\mu^+(p)\bigr).
\end{equation}
Therefore, for either value of \(\delta\), approximate stationarity of the smooth augmented Lagrangian can be expressed as approximate stationarity of the classical Riemannian Lagrangian evaluated at effective multipliers satisfying the KKT sign condition.

The following remark records the limiting relation between the two smooth models and the sharp augmented Lagrangian.

\begin{remark}\label{rem:common-smooth-sharp-limit}
The two smooth models are pointwise approximations of the sharp model.
Indeed, fix \((\bar\lambda,\bar\mu,\rho,\sigma)\) and \(p\in {\mathbb M} \).
Since \(|\bar\lambda_i|+\rho_i>0\) and \(\bar\mu_j+\sigma_j>0\), the definitions in \eqref{def:phi-tau} imply that, for every \(\delta\in\{0,1\}\), we have 
\[
\lim_{\tau\to+\infty}\phi_{\tau(|\bar\lambda_i|+\rho_i)^\delta}\bigl(h_i(p)\bigr)=|h_i(p)|,\qquad \lim_{\theta\to+\infty}\psi_{\theta(\bar\mu_j+\sigma_j)^\delta}\bigl(g_j(p)\bigr)=g_j(p)+|g_j(p)|.
\]
For both values of \(\delta\), \eqref{eq:common-smooth-model} converges pointwise to \eqref{eq:sharp-rw-explicit} as \(\tau\) and \(\theta\) goes to \(+\infty\), while \eqref{eq:common-gradient-identity} preserves the effective-multiplier interpretation for every finite \(\tau,\theta>0\).
This limiting property concerns the model family itself and does not require both smoothing parameters to diverge for every variant of Algorithm~\ref{Alg:common-smooth}.
\end{remark}

We next present a unified smooth \(\ell_1\)-type augmented Lagrangian algorithm that encompasses both models \eqref{eq:common-shifted-model} and \eqref{eq:common-multiplicative-model}  and both reference-multiplier update strategies \eqref{eq:smooth-mult-l1-classical-update} and \eqref{eq:sharp-safeguarded-multiplier-update}.
\begin{algorithm}[H]
\caption{Smooth \(\ell_1\)-type augmented Lagrangian algorithm}
\label{Alg:common-smooth}
{\scriptsize
\setlength{\abovedisplayskip}{3pt}
\setlength{\belowdisplayskip}{3pt}
\setlength{\abovedisplayshortskip}{2pt}
\setlength{\belowdisplayshortskip}{2pt}
\begin{description}[leftmargin=1.65cm,itemsep=1.5pt,topsep=1pt]

\item[Step 0.] \emph{Initialization.}
Choose \(\delta,\kappa\in\{0,1\}\), where \(\delta=0\) and \(\delta=1\) select the shifted and multiplicative models, respectively, while \(\kappa=0\) and \(\kappa=1\) select the classical and safeguarded reference-multiplier updates, respectively.
Choose \(p^0\in {\mathbb M}\), constants \(\lambda_{\min}<\lambda_{\max}\), \(\mu_{\max}>0\), \(0<\beta<1\), \(\gamma>1\), an admissible \(\ell_1\)-smoothing function \(\chi\) and an exponent \(q\geq1\) satisfying \eqref{def:q-decay}, and \(\tau_{\min},\theta_{\min}>0\).
Choose a sequence \((\varepsilon_k)_{k\in\N}\subset\Rp\) such that \(\lim_{k\to+\infty}\varepsilon_k=0\).
Choose initial reference multipliers \(\bar\lambda^1\in[\lambda_{\min},\lambda_{\max}]^s\) and \(\bar\mu^1\in[0,\mu_{\max}]^m\), initial penalty parameters \(\sigma^1\in\Rpp^m\) and \(\rho^1\in\Rpp^s\), and initial smoothing parameters \(\tau_1\geq\tau_{\min}\) and \(\theta_1\geq\theta_{\min}\), satisfying
\begin{equation}\label{eq:common-initial-parameter-control}
\rho_i^1\geq(1-\kappa)|\bar\lambda_i^1|, \qquad i=1,\ldots,s.
\end{equation}
Set \(k:=1\).

\item[Step 1.] \emph{Solve the smooth augmented subproblem.}
Compute, if possible, \(p^k\in {\mathbb M}\) such that
\begin{equation}\label{eq:common-step1}
\left\|\grad\bbL^\delta_{\tau_k,\theta_k} (p^k,\bar\lambda^k,\bar\mu^k,\rho^k,\sigma^k)\right\|\leq\varepsilon_k.
\end{equation}
If such a point cannot be computed, stop and declare failure.

\item[Step 2.] \emph{Update the effective multipliers.}
For \(i=1,\ldots,s\) and \(j=1,\ldots,m\), set
\begin{equation}\label{eq:common-effective-update}
\lambda_i^k:=\bar\lambda_i^k+\bigl(|\bar\lambda_i^k|+\rho_i^k\bigr) \chi\bigl(\tau_k(|\bar\lambda_i^k|+\rho_i^k)^\delta h_i(p^k)\bigr), \qquad \mu_j^k:=(\bar\mu_j^k+\sigma_j^k) \bigl[1+\chi\bigl(\theta_k(\bar\mu_j^k+\sigma_j^k)^\delta g_j(p^k)\bigr)\bigr].
\end{equation}

\item[Step 3.] \emph{Update the reference multipliers.}
Let \(\Pi_C\) denote the Euclidean projection onto a closed box \(C\), and set
\begin{equation}\label{eq:common-reference-update}
\bar\lambda^{k+1}:=(1-\kappa)\lambda^k+ \kappa\Pi_{[\lambda_{\min},\lambda_{\max}]^s}(\lambda^k), \qquad \bar\mu^{k+1}:=(1-\kappa)\mu^k+ \kappa\Pi_{[0,\mu_{\max}]^m}(\mu^k).
\end{equation}

\item[Step 4.] \emph{Update the penalty and smoothing parameters.}
For \(i=1,\ldots,s\) and \(j=1,\ldots,m\), compute
\begin{equation}\label{eq:common-penalty-update}
\widetilde{\rho}_i^{k+1}:=
\begin{cases}
\rho_i^k, & k=1 \text{ or } |h_i(p^k)|\leq\beta|h_i(p^{k-1})|,\\
\gamma\rho_i^k, & \text{otherwise},
\end{cases}
\qquad \sigma_j^{k+1}:=
\begin{cases}
\sigma_j^k, & k=1 \text{ or } [g_j(p^k)]_+\leq\beta[g_j(p^{k-1})]_+,\\
\gamma\sigma_j^k, & \text{otherwise}.
\end{cases}
\end{equation}
\[
\rho_i^{k+1}:=\max\big\{\widetilde{\rho}_i^{k+1},(1-\kappa)|\bar\lambda_i^{k+1}|\big\}, \qquad i=1,\ldots,s.
\]
If \(s>0\), define \(I_k^h:=1\) if \(k\geq2\) and \(|h_i(p^k)|>\beta|h_i(p^{k-1})|\) for some \(i\in\{1,\ldots,s\}\), and \(I_k^h:=0\) otherwise. For \(s>0\), choose
\begin{equation}\label{eq:common-parameter-update}
\tau_{k+1}\geq\tau_k+(1-\delta)(1-\kappa)I_k^h.
\end{equation}
If \(m>0\), define \(\Gamma_r:=\max_{1\leq j\leq m}\{\bar\mu_j^r+\sigma_j^r\},\) for each \(r\in\N,\) and choose
\begin{equation}\label{eq:common-theta-update}
\theta_{k+1} \geq \max\Big\{ \theta_{\min}, \Big[ \Gamma_{k+1}^{1-\delta} \Big( 1+\frac{\theta_k^q}{\Gamma_k^{1-\delta}} \Big) \Big]^{1/q} \Big\}.
\end{equation}

\item[Step 5.] \emph{Start a new iteration.}
Set \(k:=k+1\) and return to Step~1.

\end{description}
}
\end{algorithm}

When \(m>0\), we have \(\Gamma_k>0\) because \(\bar\mu_j^k\geq0\) and \(\sigma_j^k>0\) for every \(j=1,\ldots,m\) and \(k\in\N\).
Hence, the update of \(\theta_{k+1}\) in \eqref{eq:common-theta-update} is well defined.
When \(m=0\), the quantities \(\Gamma_k\) and \(\theta_k\) are omitted because they are associated only with inequality constraints.
This agrees with the convention that all inequality-related quantities are omitted when \(m=0\).
Similarly, when \(s=0\), the quantities \(\tau_k\), \(\tau_{\min}\), and \(I_k^h\), and their initialization and update, are omitted.
By \eqref{eq:common-gradient-identity}, Steps~1--2 of Algorithm~\ref{Alg:common-smooth} yield
\begin{equation}\label{eq:aux-gradstatcond-alg2}
\bigl\|\grad L(p^k,\lambda^k,\mu^k)\bigr\|\leq\varepsilon_k,\qquad \mu^k\in\Rp^m,\qquad k\in\N.
\end{equation}
Hence, both smooth models generate the same approximate Lagrangian-stationarity condition, with effective inequality multipliers satisfying the KKT sign requirement.
Their distinction lies in the multiplier-dependent scales appearing in the smoothing arguments and in the adaptive parameter responses imposed in Step~4.
The second binary parameter, \(\kappa\), selects the reference-multiplier update in Step~3.
The classical and safeguarded strategies are encoded simultaneously by \eqref{eq:common-reference-update} and the update of \(\rho_i^{k+1}\) in Step~4.
The next lemma records the parameter properties needed in the convergence analysis.

\begin{lemma}\label{lem:common-reference-control}
Let the sequences be generated by Algorithm~\ref{Alg:common-smooth}, and define \(M_\lambda:=\max\{|\lambda_{\min}|,|\lambda_{\max}|\}\).
Then
\begin{equation}\label{eq:common-reference-control}
|\bar\lambda_i^k| \leq \kappa M_\lambda+(1-\kappa)\rho_i^k, \qquad i=1,\ldots,s,\quad k\in\N.
\end{equation}
If \(m>0\), then there hold: 
\begin{equation}\label{eq:common-theta-growth}
\frac{\theta_{k+1}^q}{\Gamma_{k+1}^{1-\delta}} \geq 1+\frac{\theta_k^q}{\Gamma_k^{1-\delta}}.
\end{equation}
Consequently, if \(m>0\), then \(\lim_{k\to+\infty}\Gamma_k/\theta_k^q=0\) when \(\delta=0\), and \(\lim_{k\to+\infty}\theta_k=+\infty\) when \(\delta=1\).
If \(\delta=0\), \(\kappa=0\), and the equality residual test in \eqref{eq:common-penalty-update} fails infinitely many times, then
\(\lim_{k\to +\infty}\tau_k=+\infty\).
\end{lemma}

\begin{proof}
Suppose first that \(\kappa=0\).
The condition in \eqref{eq:common-initial-parameter-control} gives \(|\bar\lambda_i^1|\leq\rho_i^1\), while the update of \(\rho_i^{k+1}\) in Step~4 gives \(|\bar\lambda_i^{k+1}|\leq\rho_i^{k+1}\) for every \(k\in\N\).
If \(\kappa=1\), the initialization and the projection update \eqref{eq:common-reference-update} yield \(|\bar\lambda_i^k|\leq M_\lambda\) for every \(i\) and \(k\).
This proves \eqref{eq:common-reference-control}.
For \(m>0\), relation \eqref{eq:common-theta-growth} follows directly from \eqref{eq:common-theta-update}.
Iterating it gives \(\lim_{k\to+\infty}\theta_k^q/\Gamma_k^{1-\delta}=+\infty\), which yields the two stated consequences for \(\delta=0\) and \(\delta=1\).
Finally, if \(\delta=0\) and \(\kappa=0\), update \eqref{eq:common-parameter-update} reduces to
\(\tau_{k+1}\geq\tau_k+I_k^h\).
Hence, infinitely many failures of the equality residual test imply \(\lim_{k\to +\infty}\tau_k=+\infty\).
\end{proof}

Thus, the parameter properties used in the convergence analysis differ between the two smooth models, namely, when \(\delta=0\), the analysis uses \(\lim_{k\to+\infty}\Gamma_k/\theta_k^q=0\) and, in the classical case \(\kappa=0\), repeated failures of the equality residual test imply \(\lim_{k\to+\infty}\tau_k=+\infty\); when \(\delta=1\), the penalty scales enter the smoothing arguments directly and \(\lim_{k\to+\infty}\theta_k=+\infty\) controls the inequality terms.

\subsection{Convergence analysis}\label{subsec:common-smooth-convergence}

We first establish the properties that are independent of the reference-multiplier update.
As in the sharp case, the next result combines approximate Lagrangian stationarity with the vanishing of the effective multipliers associated with strictly inactive inequality constraints.

\begin{lemma}\label{lem:common-smooth-bounded}
Assume that Algorithm~\ref{Alg:common-smooth} generates an infinite sequence \((p^k)_{k\in\N}\).
Suppose that \(\chi\) satisfies condition \eqref{def:q-decay} with power \(q\geq1\), chosen as in step~0.
Then
\[
\lim_{k\to+\infty} \bigl\|\grad L(p^k,\lambda^k,\mu^k)\bigr\| =0, \qquad \mu^k\in\Rp^m, \qquad k\in\N.
\]
Moreover, given an infinite subset $K\subset \N$ such that  \((p^k)_{k\in K}\) converges to some \(\bar p\) that satisfies the Riemannian GMFCQ, then \((\lambda^k,\mu^k)_{k\in K}\) is bounded.
Additionally, $\lim_{k\in K}\mu_j^k=0$,   for every $j\notin\calA_+(\bar p)$. 
\end{lemma}

\begin{proof}
Since \(\lim_{k\to+\infty}\varepsilon_k=0\), it follows from  \eqref{eq:aux-gradstatcond-alg2} that $ \lim_{k\to+\infty}
        \bigl\|\grad L(p^k,\lambda^k,\mu^k)\bigr\|
        =0$.
Moreover, \(\bar\mu^k\in\Rp^m\), \(\sigma^k\in\Rpp^m\), and \(-1<\chi(t)<1\) for every \(t\in\R\).
Hence, \eqref{eq:common-effective-update} gives \(\mu_j^k>0,\) for all \(j=1,\ldots,m,\quad k\in\N\).
Therefore \(\mu^k\in\Rp^m\) for every \(k\in\N\).

Let $j\notin\calA_+(\bar p)$, i.e., \(g_j(\bar p)<0\).
Since \(\lim_{k\in K}p^k=\bar p\), there exist \(c\in(0,1]\) and \(k_0\in\N\) such that \(g_j(p^k)\leq-c\), for all \(k\in K\) and \(k\geq k_0\).
By \eqref{eq:common-effective-update} and the monotonicity of \(\chi\), for all sufficiently large \(k\in K\), we have
\[
0<\mu_j^k = \bigl(\bar\mu_j^k+\sigma_j^k\bigr) \big[1+\chi\big( \theta_k \bigl(\bar\mu_j^k+\sigma_j^k\bigr)^\delta g_j(p^k) \big)\big] \leq \bigl(\bar\mu_j^k+\sigma_j^k\bigr)\big[1+\chi\big(-c\theta_k \bigl(\bar\mu_j^k+\sigma_j^k\bigr)^\delta \big) \big].
\]
Thus, by using \eqref{def:q-decay}, we obtain
\begin{equation}\label{eq:inactive-multiplier-bound}
0<\mu_j^k\leq C_{\chi,q}\frac{\bar\mu_j^k+\sigma_j^k}{1+c^q\theta_k^q(\bar\mu_j^k+\sigma_j^k)^{\delta q}}.
\end{equation}
If \(\delta=0\), then \eqref{eq:inactive-multiplier-bound} and the definition of \(\Gamma_k\) yield
\begin{equation}\label{eq:inactive-multiplier-shifted}
0<\mu_j^k\leq\frac{C_{\chi,q}}{c^q}\frac{\bar\mu_j^k+\sigma_j^k}{\theta_k^q}\leq\frac{C_{\chi,q}}{c^q}\frac{\Gamma_k}{\theta_k^q}.
\end{equation}
By Lemma~\ref{lem:common-reference-control}, \(\lim_{k\to+\infty}\Gamma_k/\theta_k^q=0\), and hence \(\lim_{k\in K}\mu_j^k=0\).
Now suppose that \(\delta=1\).
By \eqref{eq:common-penalty-update}, the sequence \((\sigma_j^k)_{k\in\N}\) is nondecreasing, so \(\sigma_j^k\geq\sigma_j^1>0\) for every \(k\in\N\).
Since \(\bar\mu_j^k\geq0\) and \(q\geq1\), \eqref{eq:inactive-multiplier-bound} gives
\begin{equation}\label{eq:inactive-multiplier-multiplicative}
0<\mu_j^k\leq\frac{C_{\chi,q}}{c^q\theta_k^q(\bar\mu_j^k+\sigma_j^k)^{q-1}}\leq\frac{C_{\chi,q}}{c^q\theta_k^q(\sigma_j^1)^{q-1}}.
\end{equation}
By Lemma~\ref{lem:common-reference-control}, \(\lim_{k\to+\infty}\theta_k=+\infty\), and hence \(\lim_{k\in K}\mu_j^k=0\).
Thus, the last statement of the lemma holds for both \(\delta\in\{0,1\}\).

The above two conclusions together with the assumption  that \(\bar p\) satisfies the Riemannian GMFCQ, imply that the hypotheses of Lemma~\ref{lem:basic-abstract} hold.
Therefore,  we conclude that  \((\lambda^k,\mu^k)_{k\in K}\) is bounded.
\end{proof}

The next lemma is the smooth counterpart of Lemma~\ref{lem:sharp-persistent-violation}.
For the inequality constraints, persistent violation directly forces the corresponding effective multiplier to become unbounded.
For the equality constraints, the same conclusion follows from the bound on \(\bar\lambda^k\) in \eqref{eq:common-reference-control}, together with the adaptive update of \(\tau_k\) in the shifted classical case.
Consequently, the result applies to both values of \(\delta\) and to both reference-multiplier update strategies.

\begin{lemma}\label{lem:common-smooth-feasibility}
Assume that Algorithm~\ref{Alg:common-smooth} generates an infinite sequence.
Then the following statements hold:
\begin{enumerate}[label={\rm(\alph*)}]
\item For every \(i\in\{1,\ldots,s\}\) and every infinite subset \(K_i\subset\N\), if \((\lambda_i^k)_{k\in K_i}\) is bounded, then \(\lim_{k\in K_i}h_i(p^k)=0\).

\item For every \(j\in\{1,\ldots,m\}\) and every infinite subset \(K_j\subset\N\), if \((\mu_j^k)_{k\in K_j}\) is bounded, then \(\lim_{k\in K_j}[g_j(p^k)]_+=0\).

\item For every infinite subset \(K\subset\N\), if \(\lim_{k\in K}p^k=\bar p\) for some \(\bar p\in {\mathbb M} \), and \((\lambda^k,\mu^k)_{k\in K}\) is bounded, then \(\bar p\in\Omega\).
\end{enumerate}
\end{lemma}

\begin{proof}
Let \(M_\lambda:=\max\{|\lambda_{\min}|,|\lambda_{\max}|\}\) and set \(M:=\kappa M_\lambda\).
Thus, by using  Lemma~\ref{lem:common-reference-control}, we have
\begin{equation}\label{eq:common-feasibility-reference-bound}
|\bar\lambda_i^k|\leq M+(1-\kappa)\rho_i^k, \qquad i=1,\ldots,s,\quad k\in\N.
\end{equation}
We first prove item~{\rm(a)}.
Fix \(i\in\{1,\ldots,s\}\) and an infinite subset \(K_i\subset\N\).
Suppose, by contradiction, that \((\lambda_i^k)_{k\in K_i}\) is bounded, but \(\limsup_{k\in K_i}|h_i(p^k)|>0\).
If the equality residual test in \eqref{eq:common-penalty-update} failed only finitely many times, then there would exist \(k_0\in\N\) such that \(|h_i(p^k)|\leq\beta|h_i(p^{k-1})|\) for every \(k\geq k_0\).
Consequently,
\[
|h_i(p^k)|\leq\beta^{k-k_0}|h_i(p^{k_0})|, \qquad k\geq k_0,
\]
and hence \(\lim_{k\to+\infty}h_i(p^k)=0\), contradicting the preceding assumption.
Therefore, the equality residual test fails infinitely many times.
By \eqref{eq:common-penalty-update} and the update of \(\rho_i^{k+1}\) in Step~4, the sequence \((\rho_i^k)_{k\in\N}\) is nondecreasing and, whenever this test fails, \(\widetilde\rho_i^{k+1}=\gamma\rho_i^k\) and \(\rho_i^{k+1}\geq\widetilde\rho_i^{k+1}\).
Since \(\gamma>1\), it follows that
\[
\lim_{k\to+\infty}\rho_i^k=+\infty.
\]

Since \(\limsup_{k\in K_i}|h_i(p^k)|>0\), there exist \(c>0\) and an infinite subset \(\hat K_i\subset K_i\) such that \(|h_i(p^k)|\geq c\) for every \(k\in\hat K_i\).
At least one of the sets \(\{k\in\hat K_i:h_i(p^k)\geq c\}\) and \(\{k\in\hat K_i:h_i(p^k)\leq-c\}\) is infinite.
Passing to such an infinite subset \(\widetilde K_i\subset\hat K_i\), we may therefore assume that either \(h_i(p^k)\geq c\) for every \(k\in\widetilde K_i\), or \(h_i(p^k)\leq-c\) for every \(k\in\widetilde K_i\).

Suppose first that \(\delta=0\).
If \(\kappa=1\), then \eqref{eq:common-feasibility-reference-bound} gives \(|\bar\lambda_i^k|\leq M_\lambda\).
In the first alternative, Definition~\ref{def:l1-smoothing-function}, together with \(\tau_k\geq\tau_{\min}\) from Step~0 and \eqref{eq:common-parameter-update}, gives
\[
1>\chi\bigl(\tau_k h_i(p^k)\bigr)\geq d_i:=\chi(\tau_{\min}c)>0, \qquad k\in\widetilde K_i.
\]
Hence, by \eqref{eq:common-effective-update}, we conclude that \(\lambda_i^k\geq\bar\lambda_i^k+d_i\bigl(|\bar\lambda_i^k|+\rho_i^k\bigr)\geq d_i\rho_i^k-(1-d_i)M_\lambda.\)
In the second alternative, Definition~\ref{def:l1-smoothing-function} gives \(\hat d_i:=-\chi(-\tau_{\min}c)>0\), and the same argument using \eqref{eq:common-effective-update} yields
\[
\lambda_i^k\leq-\hat d_i\rho_i^k+(1-\hat d_i)M_\lambda.
\]
Since \(\lim_{k\to+\infty}\rho_i^k=+\infty\), these estimates imply \(\lim_{k\in\widetilde K_i}\lambda_i^k=+\infty\) in the first alternative and \(\lim_{k\in\widetilde K_i}\lambda_i^k=-\infty\) in the second alternative, contradicting boundedness.

Now suppose that \(\kappa=0\).
Since the \(i\)-th equality residual test fails infinitely many times, Lemma~\ref{lem:common-reference-control} gives \(\lim_{k\to+\infty}\tau_k=+\infty\), while \eqref{eq:common-feasibility-reference-bound} gives \(|\bar\lambda_i^k|\leq\rho_i^k\).
In the first alternative, set \(d_k:=\chi(\tau_kc)\).
By Definition~\ref{def:l1-smoothing-function}, \(\lim_{k\to+\infty}d_k=1\), and the monotonicity of \(\chi\) gives \(\chi(\tau_kh_i(p^k))\geq d_k\) for every \(k\in\widetilde K_i\).
Therefore, \eqref{eq:common-effective-update} yields
\[
\lambda_i^k\geq\bar\lambda_i^k+d_k\bigl(|\bar\lambda_i^k|+\rho_i^k\bigr)\geq(2d_k-1)\rho_i^k.
\]
In the second alternative, set \(\hat d_k:=-\chi(-\tau_kc)\).
Again by Definition~\ref{def:l1-smoothing-function}, \(\lim_{k\to+\infty}\hat d_k=1\), and the symmetric argument using \eqref{eq:common-effective-update} gives
\[
\lambda_i^k\leq-(2\hat d_k-1)\rho_i^k.
\]
Since \(\lim_{k\to+\infty}\rho_i^k=+\infty\), while \(\lim_{k\to+\infty}(2d_k-1)=\lim_{k\to+\infty}(2\hat d_k-1)=1\), these estimates imply \(\lim_{k\in\widetilde K_i}\lambda_i^k=+\infty\) in the first alternative and \(\lim_{k\in\widetilde K_i}\lambda_i^k=-\infty\) in the second alternative, contradicting boundedness.

Now suppose that \(\delta=1\).
In the first alternative, \(h_i(p^k)\geq c\) for every \(k\in\widetilde K_i\), and therefore
\[
\tau_k\bigl(|\bar\lambda_i^k|+\rho_i^k\bigr)h_i(p^k)\geq\tau_{\min} c\,\rho_i^k, \qquad k\in\widetilde K_i.
\]
Thus, the argument of \(\chi\) tends to \(+\infty\) along \(\widetilde K_i\), and \(\lim_{t\to+\infty}\chi(t)=1\) implies that its value is at least \(3/4\) for all sufficiently large \(k\in\widetilde K_i\).
Since \eqref{eq:common-feasibility-reference-bound} implies \(|\bar\lambda_i^k|\leq M+\rho_i^k\), relation \eqref{eq:common-effective-update} gives
\[
\lambda_i^k\geq\bar\lambda_i^k+\frac34\bigl(|\bar\lambda_i^k|+\rho_i^k\bigr)\geq-\frac14|\bar\lambda_i^k|+\frac34\rho_i^k\geq\frac12\rho_i^k-\frac14M.
\]
Hence \(\lim_{k\in\widetilde K_i}\lambda_i^k=+\infty\), contradicting the boundedness of \((\lambda_i^k)_{k\in K_i}\).
In the second alternative, \(h_i(p^k)\leq-c\) for every \(k\in\widetilde K_i\), and
\[
\tau_k\bigl(|\bar\lambda_i^k|+\rho_i^k\bigr)h_i(p^k)\leq-\tau_{\min} c\,\rho_i^k, \qquad k\in\widetilde K_i.
\]
Thus, the argument of \(\chi\) tends to \(-\infty\) along \(\widetilde K_i\), and \(\lim_{t\to-\infty}\chi(t)=-1\) implies that its value is at most \(-3/4\) for all sufficiently large \(k\in\widetilde K_i\).
Therefore,
\[
\lambda_i^k\leq\bar\lambda_i^k-\frac34\bigl(|\bar\lambda_i^k|+\rho_i^k\bigr)\leq\frac14|\bar\lambda_i^k|-\frac34\rho_i^k\leq-\frac12\rho_i^k+\frac14M.
\]
\begingroup\emergencystretch=3em
Hence \(\lim_{k\in\widetilde K_i}\lambda_i^k=-\infty\), which gives the same contradiction.
We conclude that
\[
\limsup_{k\in K_i}|h_i(p^k)|=0,
\]
and therefore \(\lim_{k\in K_i}h_i(p^k)=0\).
This proves item~{\rm(a)}.\par
\endgroup

We next prove item~{\rm(b)}.
Fix \(j\in\{1,\ldots,m\}\) and an infinite subset \(K_j\subset\N\).
Suppose, by contradiction, that \((\mu_j^k)_{k\in K_j}\) is bounded, but \(\limsup_{k\in K_j}[g_j(p^k)]_+>0\).
If the inequality residual test in \eqref{eq:common-penalty-update} failed only finitely many times, then there would exist \(k_0\in\N\) such that \([g_j(p^k)]_+\leq\beta[g_j(p^{k-1})]_+\) for every \(k\geq k_0\).
Consequently,
\[
[g_j(p^k)]_+\leq\beta^{k-k_0}[g_j(p^{k_0})]_+, \qquad k\geq k_0,
\]
which would imply \(\lim_{k\to+\infty}[g_j(p^k)]_+=0\), contradicting the preceding assumption.
Therefore, the inequality residual test fails infinitely many times.
By \eqref{eq:common-penalty-update}, the sequence \((\sigma_j^k)_{k\in\N}\) is nondecreasing and is multiplied by \(\gamma>1\) whenever this test fails.
Hence \(\lim_{k\to+\infty}\sigma_j^k=+\infty\).

Since \(\limsup_{k\in K_j}[g_j(p^k)]_+>0\), there exist \(c>0\) and an infinite subset \(\hat K_j\subset K_j\) such that \(g_j(p^k)\geq c\) for every \(k\in\hat K_j\).
By Step~0 and \eqref{eq:common-reference-update}, \(\bar\mu_j^k\geq0\) for every \(k\in\N\).
Moreover, the argument of \(\chi\) in \eqref{eq:common-effective-update} is positive for every \(k\in\hat K_j\).
Hence, by the sign property of \(\chi\),
\[
\mu_j^k=(\bar\mu_j^k+\sigma_j^k)\bigl[1+\chi\bigl(\theta_k(\bar\mu_j^k+\sigma_j^k)^\delta g_j(p^k)\bigr)\bigr]\geq\bar\mu_j^k+\sigma_j^k\geq\sigma_j^k.
\]
\begingroup\emergencystretch=3em
Thus \(\lim_{k\in\hat K_j}\mu_j^k=+\infty\), contradicting the boundedness of \((\mu_j^k)_{k\in K_j}\). Therefore, we have 
\[
\limsup_{k\in K_j}[g_j(p^k)]_+=0,
\]
and hence \(\lim_{k\in K_j}[g_j(p^k)]_+=0\).
This proves item~{\rm(b)}.\par
\endgroup

Finally, suppose that the hypotheses of item~{\rm(c)} hold.
Boundedness of \((\lambda^k,\mu^k)_{k\in K}\) implies boundedness of every component subsequence.
Applying items~{\rm(a)} and~{\rm(b)} with \(K_i=K\) and \(K_j=K\), respectively, gives
\[
\lim_{k\in K}h_i(p^k)=0,\quad i=1,\ldots,s, \qquad \lim_{k\in K}[g_j(p^k)]_+=0,\quad j=1,\ldots,m.
\]
Since \(h\) and \(g\) are continuous and \(\lim_{k\in K}p^k=\bar p\), it follows that \(h(\bar p)=0\) and \([g_j(\bar p)]_+=0\) for every \(j=1,\ldots,m\).
Therefore, \(g(\bar p)\leq0\), so \(\bar p\in\Omega\).
This proves item~{\rm(c)}.
\end{proof}

We can now combine multiplier boundedness with the residual-detection property.
As in the sharp analysis, Riemannian GMFCQ first prevents the effective multipliers from becoming unbounded, and Lemma~\ref{lem:common-smooth-feasibility} then converts their boundedness into feasibility.
Approximate Lagrangian stationarity, together with the vanishing of the effective multipliers associated with strictly inactive inequality constraints established in Lemma~\ref{lem:common-smooth-bounded}, completes the verification of the KKT conditions.

\begin{theorem}\label{thm:common-smooth-kkt}
Let \((p^k,\lambda^k,\mu^k)_{k\in\N}\) be generated by Algorithm~\ref{Alg:common-smooth}.
Assume that \(\chi\) satisfies the one-sided estimate \eqref{def:q-decay} of order \(q\), with the same exponent \(q\geq1\) chosen in Step~0.
Given an infinite subset 
$K\subset \N$ such that $(p^k)_{k\in K}$ converges to some \(\bar p\)  that satisfies the Riemannian GMFCQ, then \((\lambda^k,\mu^k)_{k\in K}\) is bounded, \(\bar p\in\Omega\), and every accumulation point of \((\lambda^k,\mu^k)_{k\in K}\) is a Lagrange multiplier for Problem~\eqref{eq:PNL} associated with \(\bar p\).
In particular, \(\bar p\) is a KKT point of Problem~\eqref{eq:PNL}.
\end{theorem}

\begin{proof}
Lemma~\ref{lem:common-smooth-bounded} implies that \((\lambda^k,\mu^k)_{k\in K}\) is bounded and
\begin{equation}\label{eq:aux-grad-mukvanishes}
\lim_{k\in K}\bigl\|\grad L(p^k,\lambda^k,\mu^k)\bigr\|=0, \qquad \lim_{k\in K}\mu_j^k=0, \quad \forall j\notin\calA_+(\bar p).
\end{equation}
It follows from the first conclusion above and Lemma~\ref{lem:common-smooth-feasibility}{\rm(c)} that \(\bar p\in\Omega\).
Let \((\bar\lambda,\bar\mu)\) be an accumulation point of \((\lambda^k,\mu^k)_{k\in K}\).
Let  an infinite subset \(\hat K\subset K\) be such that
$
\lim_{k\in\hat K}(\lambda^k,\mu^k)=(\bar\lambda,\bar\mu).
$
Since \(\mu^k\in\Rp^m\) for every \(k\in\N\), we have \(\bar\mu\in\Rp^m\).
In view of the first fact in \eqref{eq:aux-grad-mukvanishes} and the convergence convention for tangent vectors, we conclude that
$$
\bigl\|\grad L(\bar p,\bar\lambda,\bar\mu)\bigr\|=\lim_{k\in \hat K}\bigl\|\grad L(p^k,\lambda^k,\mu^k)\bigr\|=0,
$$
and hence  \(\grad L(\bar p,\bar\lambda,\bar\mu)=0.\)
Now, let \(j\notin\calA(\bar p)\).
Since \(\bar p\in\Omega\), we have \(g_j(\bar p)<0\), i.e., $j\notin\calA_+(\bar p).$ Thus, the second fact in \eqref{eq:aux-grad-mukvanishes} implies that  \(\bar\mu_j=0\).
Since this holds for every \(j\notin {\cal A}(\bar p)\), while \(g_j(\bar p)=0\) for every \(j\in {\cal A}(\bar p)\), we obtain
$\bar\mu_j g_j(\bar p)=0$, for every
$ j=1,\ldots,m.$
Consequently, \(\bar p\in\Omega\), \(\bar\mu\in\Rp^m\), \(\grad L(\bar p,\bar\lambda,\bar\mu)=0\), and \(\bar\mu_jg_j(\bar p)=0\) for every \(j=1,\ldots,m\).
Hence \((\bar\lambda,\bar\mu)\) is a Lagrange multiplier for Problem~\eqref{eq:PNL} associated with \(\bar p\), which implies that $\bar p$ is a KKT point.
\end{proof}

Theorem~\ref{thm:common-smooth-kkt} applies to both smooth models and to both multiplier-update strategies.
Relative to the sharp analysis, the smooth setting additionally uses the parameter properties established in Lemma~\ref{lem:common-reference-control}, namely, in the shifted classical variant, persistent failures of the equality residual test imply \(\lim_{k\to+\infty}\tau_k=+\infty\), while the update of \(\theta_k\) yields \(\lim_{k\to+\infty}\Gamma_k/\theta_k^q=0\) for the shifted model and \(\lim_{k\to+\infty}\theta_k=+\infty\) for the multiplicative model.
These properties are precisely those used to prove the vanishing of the effective multipliers associated with strictly inactive inequality constraints and, in the shifted classical case, to handle persistent equality-constraint violations.
Thus, the shifted and multiplicative models, together with the classical and safeguarded multiplier updates, are covered by a single convergence analysis.

\section{\texorpdfstring{Applications}{Applications}}\label{sec:numerical-experiments}

In this section, we present applications of the augmented Lagrangian models introduced in the previous sections.
These examples combine a nontrivial Riemannian search space with additional equality and inequality constraints.
We describe the models and feasible instance constructions; the convergence results apply only when their stated constraint qualification holds.

\subsection{Constrained variants of principal component analysis} \label{subsec:constrained-pca}
We consider constrained Riemannian optimization problems over the sphere \({S^{n-1}}:=\{x\in\R^{n\times 1}:\|x\|=1\}\).
We describe the models and a feasible instance construction.
We first consider the constrained principal component problem
\begin{equation}\label{eq:constrained-pca-riemannian}
\begin{aligned}
{\rm Minimize}_{x\in{S^{n-1}}}\quad& -x^\top A x\\
\text{subject to}\quad& Bx-c=0,\\
&-Cx\le0,
\end{aligned}
\end{equation} where \(A\in\mathbb S^n\) is symmetric, \(B\in\R^{s\times n}\), \(C\in\R^{m\times n}\), and \(c\in\R^s\).
Problem~\eqref{eq:constrained-pca-riemannian} is an instance of Problem~\eqref{eq:PNL} with
\[
{\mathbb M}={S^{n-1}}, \qquad f(x)=-x^\top Ax, \qquad h(x)=Bx-c, \qquad g(x)=-Cx.
\]
The equality constraints encode affine side information on the principal direction, whereas the inequalities require the solution to belong to the polyhedral cone
\(\{x\in\R^n:Cx\ge0\}.\)
When the equality constraints are absent, this reduces to a cone-constrained principal component problem \cite{DeshpandeMontanariRichard2014}; in particular, choosing\ \(C=I\) yields the nonnegative principal component analysis model studied in \cite{MontanariRichard2016,Liu_Boumal2020}.
The corresponding Riemannian gradients are
\[
\grad f(x) =-2(I-xx^\top)Ax,\qquad \grad h_i(x) =(I-xx^\top)b_i,\qquad \grad g_j(x) = -(I-xx^\top)c_j,
\]
where \(b_i^\top\) and \(c_j^\top\) denote the rows of \(B\) and \(C\), respectively.

To generate feasible instances, we first choose a planted point \(x_0\in{S^{n-1}}\) and define
\[
A=\beta x_0x_0^\top+W,
\]
where \(\beta>0\) is the signal-to-noise ratio and \(W\in\mathbb S^n\) is a Gaussian Wigner matrix generated as in \cite{MontanariRichard2016}.
The equality constraints are obtained by drawing a full-row-rank Gaussian matrix \(B\) and setting \(c=Bx_0\).
For the inequalities, let
\[
\hat q_j=q_j-(x_0^\top q_j)x_0, \qquad c_j= \frac{\hat q_j}{\|\hat q_j\|} +\kappa_jx_0, \qquad \kappa_j\ge0,
\]
where the vectors \(q_j\) are independent Gaussian samples, resampled if \(\hat q_j=0\).
Taking \(c_j^\top\) as the \(j\)-th row of \(C\) gives \(c_j^\top x_0=\kappa_j\), so that \(x_0\) is feasible.
The choice \(\kappa_j=0\) generates active inequalities, whereas \(\kappa_j>0\) yields strict feasibility.
This construction allows the dimension \(n\), the signal-to-noise ratio \(\beta\), the numbers of equality and inequality constraints, and the proportion of active inequalities to vary.
We take \(n\geq2\) and \(s<n-1\).

A second class of test problems is obtained from the classical \(\ell_1\)-relaxation of sparse principal component analysis
\cite{dAspremont2007}, which is given by 
\[
{\rm Maximize}_{x\in{S^{n-1}}} x^\top Ax \qquad \text{subject to} \qquad \|x\|_1\leq\kappa,\qquad {\kappa\geq1}.
\]
This relaxation is motivated by the implication \(\operatorname{Card}(x)\leq k\) and \(\|x\|_2=1\) implies that \(\|x\|_1\leq\sqrt{k}.\)
Introducing an auxiliary variable \(t\in\R^n\), the problem can be written as
\begin{equation}\label{eq:l1-sparse-pca}
\begin{aligned}
{\rm Minimize}_{(x,t)\in{S^{n-1}}\times\R^n}\quad& -x^\top Ax\\
\text{subject to}\quad& \sum_{i=1}^n t_i-\kappa\leq0,\\
&x_i-t_i\leq0,\qquad -x_i-t_i\leq0, \quad i=1,\ldots,n.
\end{aligned}
\end{equation}
Indeed, the last two families of inequalities imply \(t_i\geq|x_i|\), and hence \(\sum_{i=1}^n|x_i|\leq\sum_{i=1}^nt_i\leq\kappa\).
Conversely, if \(\|x\|_1\leq\kappa\), then \(t_i=|x_i|\) yields a feasible auxiliary variable.
Therefore, Problem~\eqref{eq:l1-sparse-pca} is equivalent to the \(\ell_1\)-constrained formulation.
In the notation of Problem~\eqref{eq:PNL}, with  \({\mathbb M}:={S^{n-1}}\times\R^n\) and  \(f(x,t):=-x^\top Ax\), there are no equality constraints, and the inequality functions are \(g_0(x,t):=\sum_{i=1}^n t_i-\kappa\) and, for \(i=1,\ldots,n\), \(g_i^+(x,t):=x_i-t_i\) and \(g_i^-(x,t):=-x_i-t_i.\)
All these functions are smooth on \({\mathbb M}\).
Endowing
\({S^{n-1}}\times\R^n\) with the standard product metric, their Riemannian gradients are given by 
\[
\begin{aligned}
\grad f(x,t) &= \bigl(-2(I-xx^\top)Ax,\,0\bigr), \qquad \grad g_0(x,t) = (0,\mathbf 1),\\
\grad g_i^+(x,t) &= \bigl((I-xx^\top)e_i,\,-e_i\bigr), \qquad \grad g_i^-(x,t) = \bigl(-(I-xx^\top)e_i,\,-e_i\bigr), \quad i=1,\ldots,n,
\end{aligned}
\]
where \(e_i\) denotes the \(i\)-th canonical vector of \(\R^n\) and
\(\mathbf 1=(1,\ldots,1)^\top\).

\subsection{Constrained log-determinant models on the positive definite manifold} \label{subsec:constrained-logdet-spd}

Let \(\mathbb S^p := \{X\in\mathbb R^{p\times p}:X^\top=X\}\) denote the Euclidean space of real symmetric \(p\times p\) matrices, and let
\[
\mathbb S_{+}^p := \{X\in\mathbb S^p:X\succeq0\}, \qquad \mathbb S_{++}^p := \{X\in\mathbb S^p:X\succ0\}
\]
denote the cones of positive semidefinite and positive definite matrices, respectively.
We next consider \(\mathbb S_{++}^p\) endowed with the affine-invariant metric
\(
\langle U,V\rangle_X
:=
\operatorname{tr}(X^{-1}UX^{-1}V).
\)
We consider
\begin{equation}\label{eq:general-logdet-spd}
\begin{aligned}
{\rm Minimize}_{X\in\mathbb S_{++}^p}\quad& a\log\det X +\operatorname{tr}(SX^{-1}) +\operatorname{tr}(RX) +\sum_{\ell=1}^N \omega_\ell\log(x_\ell^\top X^{-1}x_\ell)\\
\text{subject to}\quad& \operatorname{tr}(B_iX) +\operatorname{tr}(D_iX^{-1}) -b_i=0, \qquad i=1,\ldots,s,\\
& \operatorname{tr}(C_jX) +\operatorname{tr}(F_jX^{-1}) -d_j\le0, \qquad j=1,\ldots,m,
\end{aligned}
\end{equation}
where \(a\in\R\), \(S,R,B_i,D_i,C_j,F_j\in\mathbb S^p\), \(b\in\R^s\), \(d\in\R^m\), {\(x_\ell\in\R^p\setminus\{0\}\)}, and \(\omega_\ell\geq0\).
This formulation permits structural information to be imposed simultaneously on a covariance matrix and its inverse, and all objective and constraint functions are smooth on \(\mathbb S_{++}^p\).
Under the affine-invariant metric, the corresponding Riemannian gradients are
\[
\begin{aligned}
\grad f(X) &= aX-S+XRX -\sum_{\ell=1}^N \omega_\ell \frac{x_\ell x_\ell^\top} {x_\ell^\top X^{-1}x_\ell},\\
\grad h_i(X) &=XB_iX-D_i, \qquad \grad g_j(X)=XC_jX-F_j, \qquad i=1,\ldots,s,\quad j=1,\ldots,m.
\end{aligned}
\]
The class~\eqref{eq:general-logdet-spd} contains several important models.
For \(a=1\), \(R=0\), \(\omega_\ell=0\), and \(S\) equal to the sample covariance matrix, the objective becomes \( \log\det X+\operatorname{tr}(SX^{-1}), \) which is, up to an additive and a positive multiplicative constant, the negative Gaussian log-likelihood for the covariance matrix \(X\).
If the decision variable is instead the precision matrix, taking \(a=-1\), \(S=0\), and \(R\) equal to the sample covariance gives \(-\log\det X+\operatorname{tr}(RX).\)
These likelihood models are fundamental in covariance estimation, Gaussian graphical models, signal processing, bioinformatics, and portfolio optimization; see, for example,~\cite{LauritzenZwiernik2022,WonLimKimRajaratnam2013}.
The condition-number-regularized estimator of \cite{WonLimKimRajaratnam2013} minimizes the Gaussian negative log-likelihood under a direct bound on \(\operatorname{cond}(X)\).
A smooth alternative within \eqref{eq:general-logdet-spd} is obtained by imposing
\[
\operatorname{tr}(X)-\beta\leq0, \qquad \operatorname{tr}(X^{-1})-\alpha\leq0.
\]
Indeed, these inequalities imply \(\lambda_{\max}(X)\leq\beta\) and \(\lambda_{\min}(X)\geq1/\alpha\), and therefore \(\operatorname{cond}(X)\leq\alpha\beta\).
They provide simultaneous control of the largest and smallest eigenvalues while preserving smoothness on \(\mathbb S_{++}^p\).
By taking \(N\geq1\), \(a=1\), \(S=R=0\), and \(\omega_\ell=p/N\), the objective function reduces to Tyler's loss
\(
        \log\det X+
        \frac{p}{N}\sum_{\ell=1}^N
        \log(x_\ell^\top X^{-1}x_\ell).
\)
Since this function is invariant under positive rescaling, a normalization such as \(\operatorname{tr}(X)=p\) is imposed.
When a minimizer exists, this yields Tyler's robust scatter estimator for elliptical and heavy-tailed distributions \cite{DanonGarber2022,Tyler1987}.
Additional equations and inequalities can encode Toeplitz, banded Toeplitz,  and group-symmetric covariance models, which arise in direction-of-arrival estimation, array processing, wireless communication, finance, and robust subspace estimation; see~\cite{SunBabuPalomar2016}.

The simultaneous presence of \(X\) and \(X^{-1}\) in the constraints is also natural in Gaussian graphical modeling.
For a graph
\(G=(V,E)\), conditions of the form
\[
(X^{-1})_{ij}=0,\qquad ij\notin E,\quad {i\ne j}, \qquad\text{and}\qquad -X_{ij}\leq0,\qquad ij\in E,
\]
combine conditional-independence restrictions with positive association.
Such mixed covariance--precision constraints occur in locally associated Gaussian graphical models and mixed convex exponential families
\cite{LauritzenZwiernik2022}.
If \(X\) represents the precision matrix,
entrywise inequalities \(X_{ij}\leq0\), \(i\ne j\), instead produce attractive or multivariate totally positive Gaussian models.

Another particular case is information-theoretic metric learning.
Given a reference Mahalanobis matrix \(X_0\succ0\), choosing
\(a=-1\), \(S=0\), and \(R=X_0^{-1}\) gives, up to constants,
\[
\operatorname{tr}(XX_0^{-1})-\log\det(XX_0^{-1})-p,
\]
the logdet divergence from \(X\) to \(X_0\).
Similarity and dissimilarity information for pairs of observations is represented by smooth linear inequalities
\[
z_\ell^\top Xz_\ell-u_\ell\leq0, \qquad \ell_\ell-z_\ell^\top Xz_\ell\leq0,
\]
where \(z_\ell\) is the difference between two observations.
This is the information-theoretic metric-learning model of
\cite{DavisKulisJainSraDhillon2007}, with applications to nearest-neighbor
classification, semi-supervised clustering, information retrieval, and kernel learning.

Log-determinant objectives also appear in variational characterizations of quasi-Newton updates.
For example, taking \(a=-1\), \(S=0\), and
\(R=H_k\succ0\) yields
\[
\operatorname{tr}(H_kX)-\log\det X.
\]
With \(H_k\) the current inverse Hessian approximation and \(s_k^\top y_k>0\),  the secant equation \(Xs_k=y_k\), written as \(p\) scalar
linear equalities, gives the variational characterization of the BFGS update established in~\cite{Fletcher1991}; the corresponding dual formulation gives the DFP update.

A feasible planted matrix can be constructed as follows: \(X_0=Q\operatorname{Diag}(\lambda_1,\ldots,\lambda_p)Q^\top\), where
\(Q\) is orthogonal and \(\lambda_i>0\).
Given randomly generated symmetric
matrices \(B_i,D_i,C_j,F_j\), we set
\[
b_i:={\operatorname{tr}(B_iX_0)+\operatorname{tr}(D_iX_0^{-1})}, \qquad d_j:={\operatorname{tr}(C_jX_0)+\operatorname{tr}(F_jX_0^{-1})}+\kappa_j, \qquad \kappa_j\geq0.
\]
Then \(h_i(X_0)=0\) and \(g_j(X_0)=-\kappa_j\leq0\).
Hence,
\(\kappa_j=0\) generates an active inequality, whereas
\(\kappa_j>0\) gives strict feasibility.
Gaussian instances can be obtained
by sampling from \({\cal N}(0,X_0)\), while elliptical or heavy-tailed samples provide robust Tyler-type instances.
This construction allows the dimension, sample size, spectrum and condition number of \(X_0\), numbers of constraints, and proportion of active inequalities to vary.

\section{Numerical experiments}\label{sec:numerics}

This section reports numerical experiments to illustrate the performance of Algorithm~\ref{Alg:common-smooth} on the applications of Section~\ref{sec:numerical-experiments}. The codes were implemented in MATLAB (R2024b, version 24.2.0.2712019) and are available for download at \url{https://github.com/lfprudente/Sl1AL.git}. All tests were conducted on a computer with a 3.7\,GHz Intel Core i5 6-core processor and 8GB 2667MHz DDR4 RAM, running macOS Sequoia (15.7.8).

For solving the subproblem at Step~1, we use the \texttt{rlbfgs} routine, which implements a Riemannian limited-memory BFGS algorithm for unconstrained optimization~\cite{Huang2015}, available in the Manopt toolbox (version 7.1). Given tolerances $\varepsilon_{\mathrm{feas}},\varepsilon_{\mathrm{opt}},\varepsilon_{\mathrm{compl}}>0$, we declare success at outer iteration $k$, with $(p^k,\lambda^k,\mu^k)$, when
\begin{equation}\label{eq:stop-feas}
\max\{\|h(p^k)\|_\infty,\|g(p^k)_+\|_\infty\}\le\varepsilon_{\mathrm{feas}},
\end{equation}
\begin{equation}\label{eq:stop-compl}
\max_{j=1,\ldots,m}\{|\min\{-g_j(p^k),\mu_j^k\}|\}\le\varepsilon_{\mathrm{compl}},
\end{equation}
\begin{equation}\label{eq:stop-opt}
\|\grad L(p^k,\lambda^k,\mu^k)\|\le\varepsilon_{\mathrm{opt}}.
\end{equation}
We also stop, declaring failure, if the penalty parameter exceeds $\rho_{\max}=10^{20}$, if the outer-iteration budget of $100$ is exhausted, or if the inner solver fails to reduce the subproblem's stationarity residual on two consecutive outer iterations while the iterate is already feasible.

Throughout, we set $\lambda_{\min}=-10^8$, $\lambda_{\max}=\mu_{\max}=10^8$, $\gamma=10$, $\beta=0.5$, $\tau_{\min}=\theta_{\min}=1$, $\varepsilon_{\mathrm{feas}}=\varepsilon_{\mathrm{opt}}=\varepsilon_{\mathrm{compl}}=10^{-4}$, and $\bar\lambda_i^1=\bar\mu_j^1=0$ for every $i,j$. As tolerance for the subproblem at outer iteration~$k$, we set $\varepsilon_1=\sqrt{\varepsilon_{\mathrm{opt}}}$, tightening it toward $\varepsilon_{\mathrm{opt}}$ once the iterate is already nearly feasible and stationary, and leaving it unchanged otherwise. For the initial penalty parameters, following the heuristic of~\cite[p.153]{BirginMatinez2014}, we set
$$\rho_i^1=\max\Big\{10^{-8},\min\Big\{10\frac{\max\{1,|f(p^0)|\}}{\max\{1,\phi_{\tau_1}(h_i(p^0))\}},10^8\Big\}\Big\}, \ i=1,\ldots,s,$$
and 
$$\sigma_j^1=\max\Big\{10^{-8},\min\Big\{10\frac{\max\{1,|f(p^0)|\}}{\max\{1,\psi_{\theta_1}^+(g_j(p^0))\}},10^8\Big\}\Big\}, \ j=1,\ldots,m.$$

Beyond its initial value $\theta_{\min}$, Algorithm~\ref{Alg:common-smooth} requires $\theta_k$ to satisfy the lower bounds in \eqref{eq:common-theta-update}, but this minimal choice converges far too slowly in practice. We take:
\begin{equation}\label{eq:gammasm}
\theta_{k+1}=\max\Big\{\theta_{\min},\ \big[\Gamma_{k+1}^{1-\delta}\big(1+\theta_k^q/\Gamma_k^{1-\delta}\big)\big]^{1/q},\ \big[1+(\gamma_{sm}-1)J_k\big]\theta_k\Big\},
\end{equation}
where $\gamma_{sm}\geq1$ is a growth factor and $J_k:=1$ if $k\ge2$ and the feasibility and complementarity residuals fail to decrease by the factor $\beta$, and $J_k:=0$ otherwise. The last term in~\eqref{eq:gammasm} is a geometric floor, multiplying $\theta_k$ by $\gamma_{sm}$ whenever feasibility and complementarity stall. We investigate the choice of $\gamma_{sm}$ in the experiments below. (For $\tau_k$, the analogous minimal choice in \eqref{eq:common-parameter-update} already works well in practice, so we use it unchanged.)

The experiments below investigate the choice of $\delta$, $\kappa$, $\gamma_{sm}$, and the smoothing function on the three applications of Section~\ref{sec:numerical-experiments}. We considered:
\begin{itemize}
\item Problem~\eqref{eq:constrained-pca-riemannian} with $n\in\{500,1000,2000\}$ and $10$ seeds each.
\item Problem~\eqref{eq:l1-sparse-pca} with $n\in\{50,100,200\}$ and $5$ seeds each (so $m=2n+1$ inequalities).
\item Problem~\eqref{eq:general-logdet-spd} with $p\in\{40,80,160\}$ and $10$ seeds each;
\end{itemize}
$75$ random instances in total, each with its own randomly generated data and constraints. The initial point $p^0$ was drawn at random on the manifold for all three problems.

\subsection{Necessity of the geometric floor on $\theta$}

Running the full battery of $75$ instances at $(\delta,\kappa)=(0,1)$ with log-cosh and without the geometric floor ($\gamma_{sm}=1$ in \eqref{eq:gammasm}) causes every instance to exhaust the outer-iteration budget. None converges. The cause is uniform across failures: \eqref{eq:stop-feas} and \eqref{eq:stop-opt} are satisfied, but \eqref{eq:stop-compl} never is.

To confirm that the failure is not merely due to an insufficient outer-iteration limit, we solved a single small instance of Problem~\eqref{eq:l1-sparse-pca} ($n=10$) at $(\delta,\kappa)=(0,0)$ with log-cosh and $\gamma_{sm}=1$, raising the outer-iteration budget to $20\,000$. The run still fails. After $20\,000$ iterations ($460.0$s), $\theta_k$ reaches only $454$, and the complementarity residual stays at $8.39\times10^{-3}$, two orders of magnitude above tolerance. Solving the same instance, still at $(\delta,\kappa)=(0,0)$ with log-cosh, but now with the floor ($\gamma_{sm}=2$), converges in $16$ outer iterations and $5.6$s, with $\theta_k=4.18\times10^4$, almost three orders of magnitude larger than what $20\,000$ iterations of additive growth ever reach.

Equation~\eqref{eq:inactive-multiplier-shifted} and Lemma~\ref{lem:common-reference-control} explain why. The first bounds the effective multiplier on the order of $\Gamma_k/\theta_k^q$, so complementarity can only be driven below tolerance once $\theta_k^q$ is large relative to $\Gamma_k$. The second guarantees that, even without the floor, $\theta_k^q/\Gamma_k^{1-\delta}$ grows by at least $1$ at every iteration, so $\theta_k$ does eventually grow without bound and complementarity does eventually hold. But this growth is only additive, so reaching the needed scale can take an impractical number of iterations. The floor, by contrast, multiplies $\theta_k$ by $\gamma_{sm}$ each time $J_k=1$, reaching the same scale in far fewer iterations. The floor is therefore not a minor speedup. It is what makes the method practical.

\subsection{Joint influence of $(\delta,\kappa)$ and the smoothing function}

As the previous section shows, $\gamma_{sm}=1$ leaves $\theta_k$ growing too slowly for complementarity to converge in practice. We therefore fix $\gamma_{sm}=2$ for the rest of this section. Preliminary tests indicated that $\nu=2$ and $r=2$ are the best parameters for the density-based (Example~\ref{ex:density}) and hyperbolic (Example~\ref{ex:chi-r}) smoothing functions, respectively, so from here on we only consider these two choices.

\begin{figure}[H]
    \centering \footnotesize
    \setlength{\tabcolsep}{0pt}
    \begin{tabular}{ccc}
     (a)    log-cosh & (b) density-based ($\nu=2$) &(c) hyperbolic ($r=2$) \\
       \includegraphics[width=0.33\linewidth]{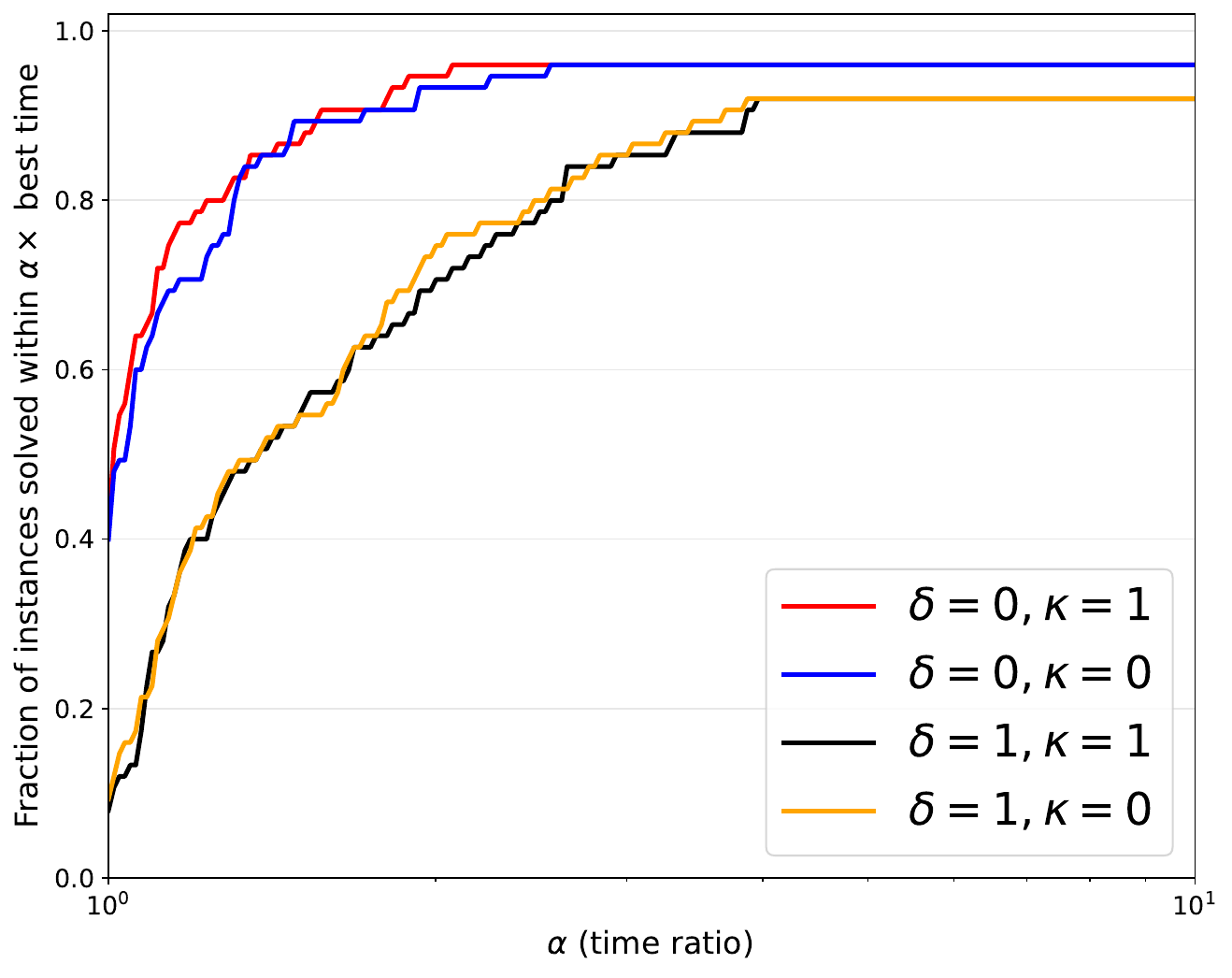} &
       \includegraphics[width=0.33\linewidth]{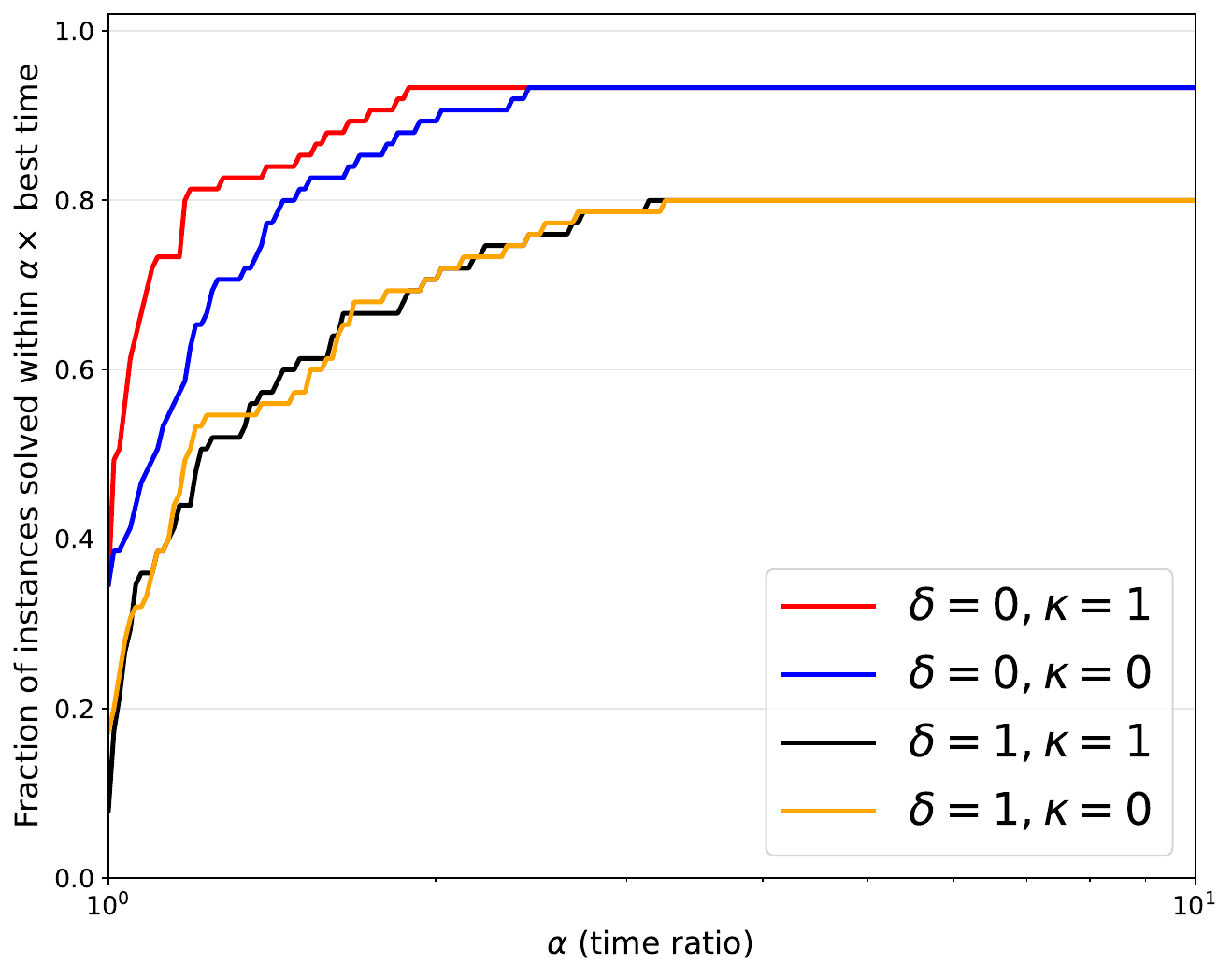} &
       \includegraphics[width=0.33\linewidth]{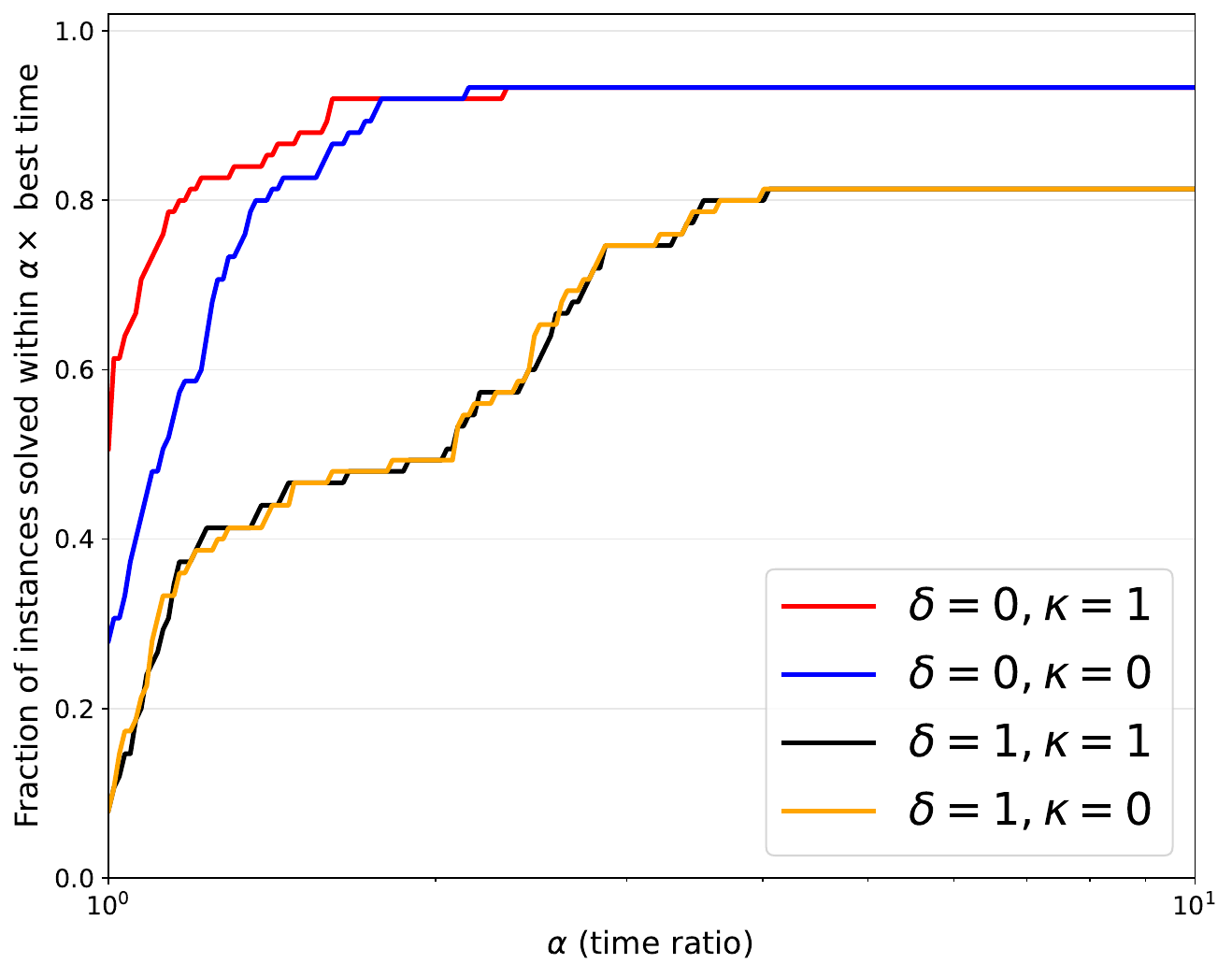} \\
    \end{tabular}
    \caption{Performance profile over the $4$ $(\delta,\kappa)$ combinations ($\gamma_{sm}=2$), smoothing function fixed at (a) log-cosh (Example~\ref{ex:logcosh}); (b) density-based $\nu=2$ (Example~\ref{ex:density}); (c) hyperbolic $r=2$ (Example~\ref{ex:chi-r}).}
    \label{fig:profile-12battery-nofloor-logcosh}
\end{figure}

To investigate the joint effect of $\delta$, $\kappa$, and the choice of smoothing function on the three applications of Section~\ref{sec:numerical-experiments}, we solved all $4\times3=12$ combinations of $(\delta,\kappa)$ and smoothing function on the same $75$ instances. We report the results as performance profiles~\cite{Dolan2002}.
Figure~\ref{fig:profile-12battery-nofloor-logcosh} shows the performance profiles, organized by smoothing function. Table~\ref{tab:battery12-nofloor} reports the fraction fastest and the success rate behind each curve.

\begin{table}[H]
\centering
\begin{tabular}{lcccc}
\toprule
 & $(\delta,\kappa)=(0,1)$ & $(0,0)$ & $(1,1)$ & $(1,0)$ \\
\midrule
log-cosh & $\mathbf{41\%}$ / $\mathbf{96\%}$ & $40\%$ / $96\%$ & $8\%$ / $92\%$ & $9\%$ / $92\%$ \\
density-based ($\nu=2$) & $\mathbf{35\%}$ / $\mathbf{93\%}$ & $35\%$ / $93\%$ & $8\%$ / $80\%$ & $17\%$ / $80\%$ \\
hyperbolic ($r=2$) & $\mathbf{51\%}$ / $\mathbf{93\%}$ & $28\%$ / $93\%$ & $8\%$ / $81\%$ & $8\%$ / $81\%$ \\
\bottomrule
\end{tabular}
\caption{Fraction fastest / success rate, for the $4\times3$ joint grid of $(\delta,\kappa)$ and smoothing function ($\gamma_{sm}=2$).}
\label{tab:battery12-nofloor}
\end{table}

Success rate depends mainly on $\delta$. The $\delta=0$ configurations, $(0,1)$ and $(0,0)$, succeed on $93\%$--$96\%$ of the instances for every smoothing function. The $\delta=1$ configurations, $(1,1)$ and $(1,0)$, succeed less often, $80\%$--$92\%$, again for every smoothing function. Speed instead depends on both $\delta$ and $\kappa$: $(\delta,\kappa)=(0,1)$ is the fastest configuration for every smoothing function.

The shape of the curves follows a related but distinct pattern. For log-cosh, $(0,1)$ and $(0,0)$ stay close throughout the curve, almost indistinguishable, and both sit well above $(1,1)$ and $(1,0)$. For density-based and hyperbolic, $(0,0)$ falls visibly behind $(0,1)$ over most of the curve, only catching up once $\alpha$ is large, while $(1,1)$ and $(1,0)$ remain well below both.
These patterns have a common cause: the cost of the subproblems. At $\delta=1$, the reference multiplier and the penalty parameter enter the smoothing argument directly, through $\tau_{i,1}=\tau(|\bar\lambda_i|+\rho_i)$ and $\theta_{j,1}=\theta(\bar\mu_j+\sigma_j)$ in \eqref{eq:common-smoothing-scales}. Since $\rho_i$ and $\sigma_j$ grow on their own as the outer iterations proceed, this growth feeds directly into the smoothing argument, making the subproblem sharper, and sharper means harder to solve. At $\delta=0$, the argument is scaled by $\tau$ or $\theta$ alone, so it does not inherit this growth. This explains why $\delta=0$ is both more robust and faster.

For $\kappa$, we checked that the safeguarding projection in \eqref{eq:common-reference-update} never clips a multiplier, for $(\delta,\kappa)=(0,1)$. So the only real difference between $\kappa=0$ and $\kappa=1$ is whether $\tau_k$ is forced to grow in \eqref{eq:common-parameter-update}: it is at $\kappa=0$, it never is at $\kappa=1$. As with $\delta$, growing the smoothing parameter makes the subproblem harder, which explains why $\kappa=0$ ends up behind $\kappa=1$. This effect is more pronounced for density-based and hyperbolic, but only when $\delta=0$. At $\delta=1$, by contrast, the forcing term in \eqref{eq:common-parameter-update} already vanishes for both values of $\kappa$, so $\tau_k$ never depends on $\kappa$ there. With the safeguarding box also inactive, $(1,1)$ and $(1,0)$ carry out the identical computation. Their curves lie almost on top of each other for every smoothing function. The difference is only due to timing noise.

\begin{figure}[H]
\centering
\includegraphics[width=0.45\textwidth]{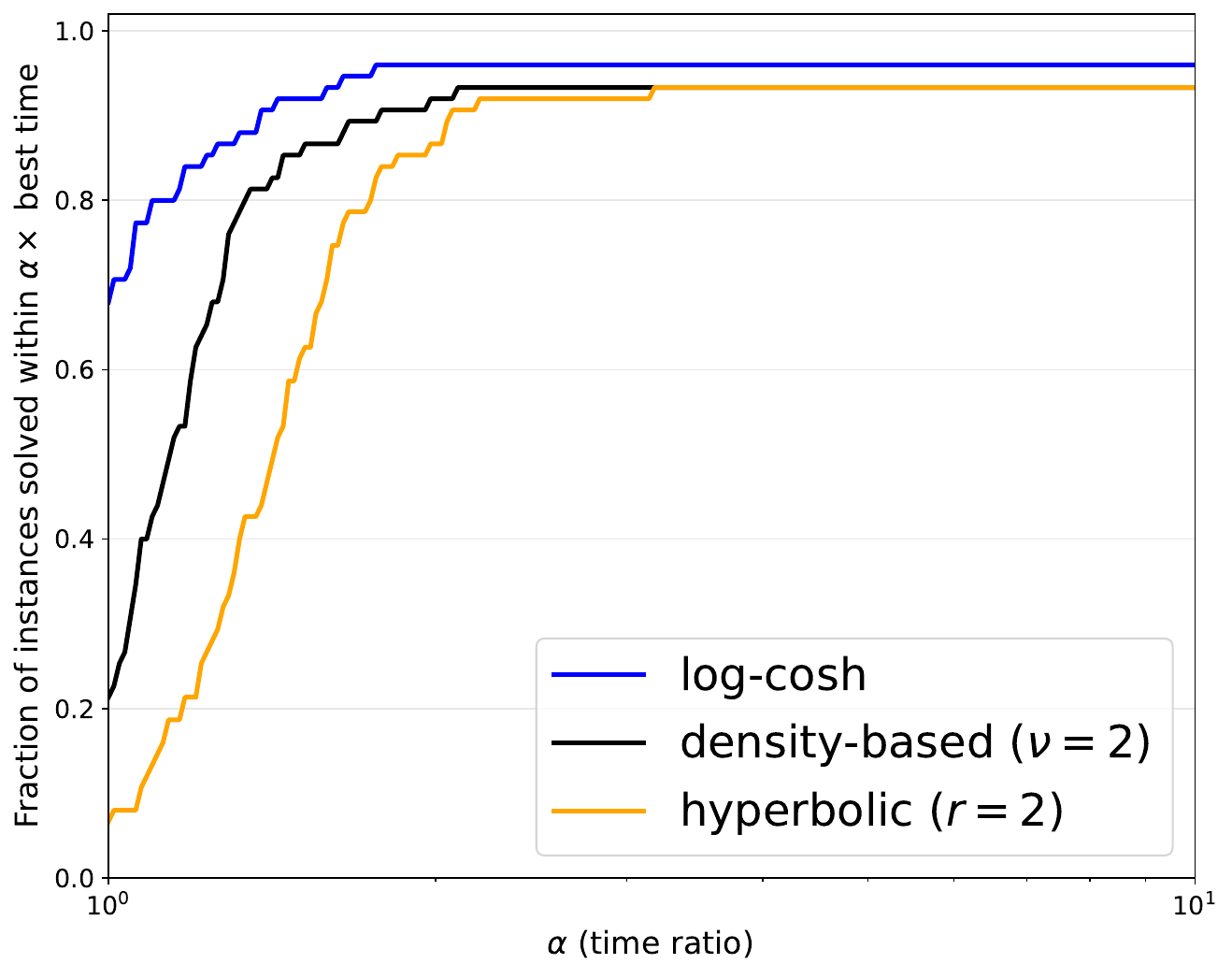}
\caption{Performance profile at $(\delta,\kappa)=(0,1)$, the winner for every smoothing function, comparing log-cosh, density-based ($\nu=2$), and hyperbolic ($r=2$) head to head.}
\label{fig:profile-12battery-nofloor-bestperS}
\end{figure}

Given this, we adopt $(\delta,\kappa)=(0,1)$ for the rest of the section. Figure~\ref{fig:profile-12battery-nofloor-bestperS} compares the three smoothing functions head to head at this configuration. As can be seen, log-cosh is the fastest, followed by density-based and then hyperbolic. We therefore fix log-cosh as well for the rest of the section.

\subsection{Influence of $\gamma_{sm}$}

\begin{figure}[H]
\centering
\includegraphics[width=0.45\textwidth]{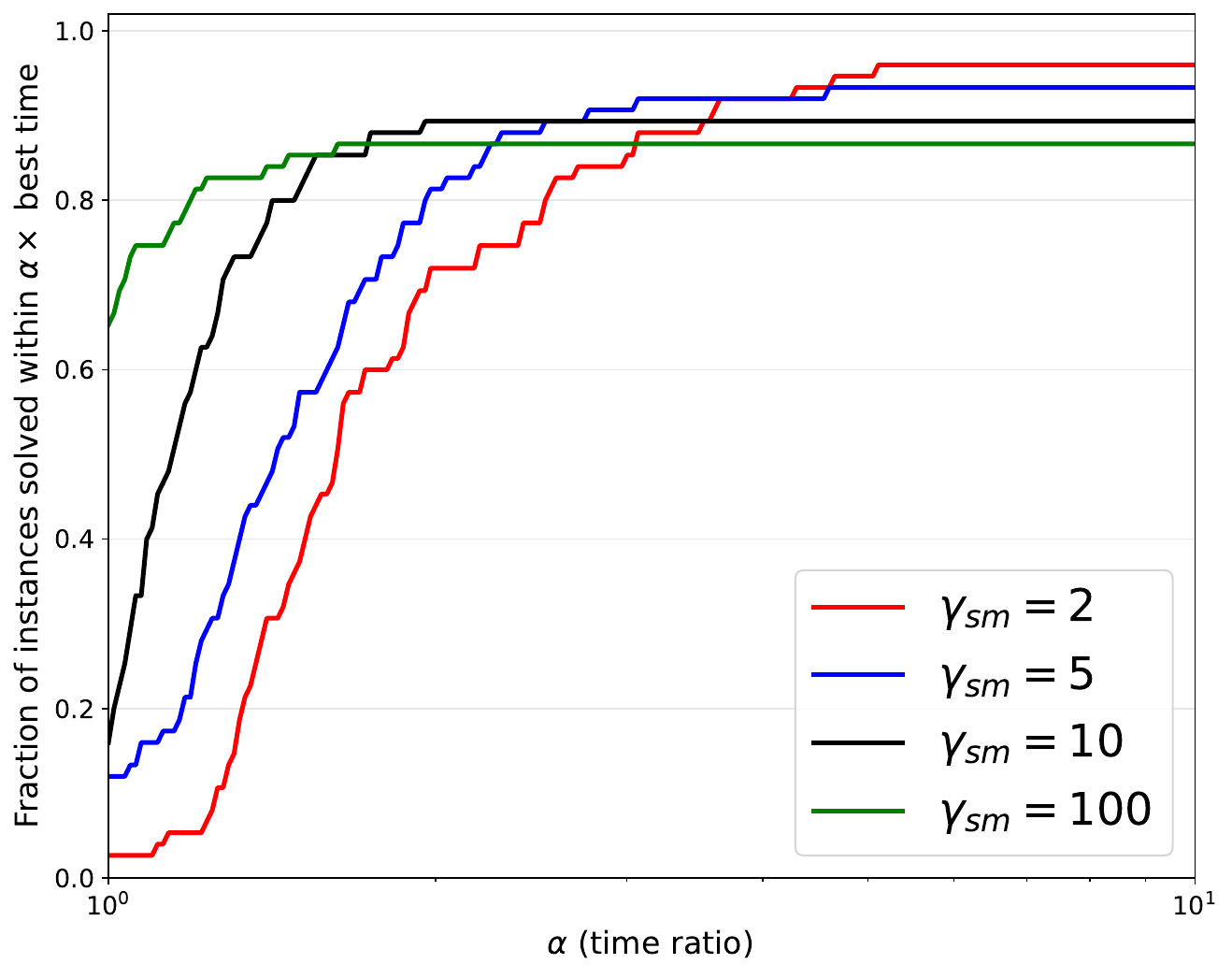}
\caption{Performance profile over the $75$ instances, $(\delta,\kappa)=(0,1)$, log-cosh, for $\gamma_{sm}\in\{2,5,10,100\}$.}
\label{fig:profile-gammasm-sensitivity}
\end{figure}

With $(\delta,\kappa)=(0,1)$ and log-cosh fixed, Figure~\ref{fig:profile-gammasm-sensitivity} and Table~\ref{tab:gammasm-sensitivity} compare $\gamma_{sm}\in\{2,5,10,100\}$. This is exactly the trade-off we expect. A larger $\gamma_{sm}$ drives $\theta_k$ up faster, forcing complementarity sooner, but it also makes each subproblem harder to solve, so robustness suffers. All four values follow this ordering: fraction fastest rises monotonically with $\gamma_{sm}$ ($3\%\to12\%\to16\%\to65\%$), while success rate falls just as consistently ($96\%\to93\%\to89\%\to87\%$). Prioritizing robustness over speed, we keep $\gamma_{sm}=2$ as the reference value.

\begin{table}[H]
\centering
\begin{tabular}{cccc}
\toprule
$\gamma_{sm}=2$ & $5$ & $10$ & $100$ \\
\midrule
 $3\%$ / $96\%$ & $12\%$ / $93\%$ & $16\%$ / $89\%$ & $65\%$ / $87\%$ \\
\bottomrule
\end{tabular}
\caption{Fraction fastest / success rate, over the $75$ instances, for $\gamma_{sm}\in\{2,5,10,100\}$, $(\delta,\kappa)=(0,1)$, log-cosh.}
\label{tab:gammasm-sensitivity}
\end{table}

We also tested applying a similar geometric floor to $\tau$, incorporating the term
$$\big[1+(\gamma_{sm}-1)(1-\delta)(1-\kappa)I_k^h\big]\tau_k$$
in \eqref{eq:common-parameter-update}. A comparison using $(\delta,\kappa)=(0,0)$, with the floor on $\tau$ against without it, shows that the floor never reduces the number of outer iterations. It also makes the method slower: the version without the floor is faster on $65\%$--$80\%$ of the instances, against only $20\%$--$35\%$ for the version with it, across all three smoothing functions. We therefore do not use a floor on $\tau$.


\subsection{Results on the three applications}

Table~\ref{tab:final} reports, for each application and size, the success rate over the seeds, the average number of outer iterations and CPU time (conditioned on success), and the average final feasibility ($\|c\|_\infty$), complementarity and Riemannian Lagrangian-gradient residuals, for $(\delta,\kappa)=(0,1)$, $\gamma_{sm}=2$, and the log-cosh smoothing function. A complete table of results for every one of the $75$ instances, including the objective function value, is available in the same repository as the codes.

\begin{table}[H]
\centering
\begin{tabular}{llcccccc}
\toprule
Problem & size & succ.\ (\%) & outiter & time (s) & $\|c\|_\infty$ & compl. & $\|\grad L\|$ \\
\midrule
 & 500 & 100 & 14.6 & 0.99 & 1.2e-05 & 5.4e-05 & 7.5e-05 \\
\eqref{eq:constrained-pca-riemannian} & 1000 & 100 & 12.5 & 1.39 & 2.3e-05 & 1.9e-05 & 6.8e-05 \\
 & 2000 & 100 & 13.5 & 4.23 & 2.4e-05 & 4.0e-05 & 7.6e-05 \\ \hline
 & 50 & 100 & 18.2 & 33.05 & 0.0e+00 & 5.8e-05 & 8.7e-05 \\
\eqref{eq:l1-sparse-pca} & 100 & 80 & 18.0 & 73.97 & 0.0e+00 & 8.4e-05 & 2.1e-02 \\
 & 200 & 60 & 17.0 & 167.77 & 0.0e+00 & 1.0e-04 & 1.1e-03 \\ \hline
 & 40 & 100 & 14.7 & 0.66 & 1.6e-06 & 4.8e-05 & 5.4e-05 \\
\eqref{eq:general-logdet-spd} & 80 & 100 & 15.1 & 1.25 & 1.7e-06 & 4.8e-05 & 3.6e-05 \\
 & 160 & 100 & 14.3 & 3.37 & 4.8e-06 & 3.1e-05 & 3.1e-05 \\
\bottomrule
\end{tabular}
\caption{Results on Problems~\eqref{eq:constrained-pca-riemannian}, \eqref{eq:l1-sparse-pca} and \eqref{eq:general-logdet-spd}, default configuration: $(\delta,\kappa)=(0,1)$, $\gamma_{sm}=2$, and the log-cosh smoothing function.}
\label{tab:final}
\end{table}

Problems~\eqref{eq:constrained-pca-riemannian} and~\eqref{eq:general-logdet-spd} are solved on every seed and every size, in about $12$--$15$ outer iterations and under five seconds even at the largest sizes. Problem~\eqref{eq:l1-sparse-pca} is markedly more expensive, tens to a few hundred seconds, and its success rate degrades with $n$: $100\%$ at $n=50$, $80\%$ at $n=100$, and $60\%$ at $n=200$. Every failure has the same reason: the inner solver stalls twice while the iterate is already feasible. This is also why the average $\|\grad L\|$ reported for $n=100$ and $n=200$ exceeds the prescribed tolerance: the average is taken over all seeds, including the failed ones, and every successful instance in fact satisfies $\|\grad L\|\le\varepsilon_{\mathrm{opt}}$. The outer-iteration count stays essentially flat ($17$--$18$) across all three sizes, so the growing time comes from each subproblem becoming more expensive as $n$ grows. Unlike Problems~\eqref{eq:constrained-pca-riemannian} and~\eqref{eq:general-logdet-spd}, whose constraint count stays fixed regardless of size, Problem~\eqref{eq:l1-sparse-pca} has $m=2n+1$ inequality constraints, which adds further to the subproblem's cost as $n$ increases.

Overall, the default configuration $(\delta,\kappa)=(0,1)$, $\gamma_{sm}=2$, and log-cosh converges reliably, in a modest number of outer iterations, on all three applications.

\section{Concluding remarks}\label{sec:conclusion}
We developed an intrinsic augmented Lagrangian framework for equality- and inequality-constrained optimization on Riemannian manifolds.
The sharp support-function model identifies the effective-multiplier mechanism underlying exact \(\ell_1\)-type penalization, while the shifted and multiplicative smooth models provide differentiable realizations of the same structure.
The unified algorithm accommodates classical and safeguarded reference-multiplier updates, and the convergence analysis shows that every primal accumulation point satisfying the Riemannian GMFCQ is feasible and satisfies the KKT conditions.
The analysis also isolates the adaptive controls required in the smooth setting: a residual-driven equality mechanism, with additional smoothing only in the shifted classical case, and an intrinsic update of the inequality smoothing parameter that ensures vanishing multipliers for strictly inactive inequalities without auxiliary exogenous control sequences.
Future work includes the development of local convergence and complexity results.

\bibliographystyle{plain}
\bibliography{SmoothingEAugLag}

\end{document}